\documentclass[9pt]{article}
\usepackage{float}
\usepackage{footmisc}
\usepackage{bbm}
\usepackage{palatino}
\usepackage{caption}
\usepackage[mathscr]{euscript}
\usepackage{comment}
\usepackage[a4paper, portrait, margin=1.1811in]{geometry}
\usepackage[english]{babel}
\usepackage{amssymb}
\usepackage{mathtools}

\usepackage{amsmath, bm}
\usepackage{amsthm}
\usepackage{tikz-cd}
\usepackage{tikz}
\usepackage[utf8]{inputenc}
\usepackage[T1]{fontenc}
\usepackage{helvet}
\usepackage{etoolbox}
\usepackage{amsmath}
\usepackage{graphicx}
\usepackage{titlesec}
\usepackage{caption}
\usepackage{booktabs}
\usepackage{xcolor} 
\usepackage[colorlinks, citecolor=cyan]{hyperref}
\usepackage{caption}
\graphicspath{{./images/}}
\usepackage{scrextend}
\usepackage{fancyhdr}
\usepackage{graphicx}
\newtheorem{Lem}{Lemma}
\newtheorem{thm}{Theorem}
\newtheorem*{teo*}{Theorem}
\newtheorem{Ex}{Example}
\newtheorem*{Ex*}{Example}
\newtheorem{De}{Definition}

\newtheorem{Pro}{Proposition}
\newtheorem{Cor}{Corollary}
\newtheorem{Rem}{Remark}
\fancypagestyle{plain}{
	\fancyhf{}

}

\makeatletter
\patchcmd{\@maketitle}{\LARGE \@title}{\fontsize{16}{19.2}\selectfont\@title}{}{}
\makeatother
\usetikzlibrary{positioning}
\usetikzlibrary{arrows.meta}
\usetikzlibrary{bending}
\usetikzlibrary{arrows}
\usetikzlibrary{decorations.pathmorphing}
\usepackage{authblk}

\newsavebox\affbox
\author[1]{\textbf{Habib Benziadi}}
\author[2]{\textbf{Antonio L\'opez Almorox}}
\author[3]{\textbf{Carlos Tejero Prieto}}

\affil[1,2,3]{{Departamento de Matemáticas, $^\text{1,3}$Instituto de Física Fundamental y Matemáticas,}\newline \ {Universidad de Salamanca,  Plaza de la Merced 4, 37008, Salamanca, Spain}}

\titlespacing\section{0pt}{12pt plus 4pt minus 2pt}{0pt plus 2pt minus 2pt}
\titlespacing\subsection{12pt}{12pt plus 4pt minus 2pt}{0pt plus 2pt minus 2pt}
\titlespacing\subsubsection{12pt}{12pt plus 4pt minus 2pt}{0pt plus 2pt minus 2pt}

\titleformat{\section}{\normalfont\fontsize{10}{15}\bfseries}{\thesection.}{1em}{}
\titleformat{\subsection}{\normalfont\fontsize{10}{15}\bfseries}{\thesubsection.}{1em}{}
\titleformat{\subsubsection}{\normalfont\fontsize{10}{15}\bfseries}{\thesubsubsection.}{1em}{}

\titleformat{\author}{\normalfont\fontsize{10}{15}\bfseries}{\thesection}{1em}{}

\title{\textbf{\huge 
Adjoint symmetries of harmonic maps into  principal bundles and central connections 
}}  
\date{}
\begin{document}
\pagestyle{headings}	
\newpage
\setcounter{page}{1}
\renewcommand{\thepage}{\arabic{page}}
\captionsetup[figure]{labelfont={bf},labelformat={default},labelsep=period,name={Figure }}	\captionsetup[table]{labelfont={bf},labelformat={default},labelsep=period,name={Table }}
\setlength{\parskip}{0.5em}
\newcommand{\Vol}{\operatorname{Vol}}
\newcommand{\Ad}{\operatorname{Ad}}
\newcommand{\Hom}{\operatorname{Hom}}
\newcommand{\Id}{\operatorname{Id}}
\newcommand{\Tr}{\operatorname{Tr}}
\newcommand{\Dim}{\operatorname{dim}}
\newcommand{\X}{\mathfrak{X}}
\newcommand{\Aut}{\mathrm{Aut}}
\newcommand{\cin}{{C^\infty}}
\newcommand{\R}{\mathbb{R}}
\newcommand{\Dif}{\mathrm{Diff}}
\newcommand{\Ima}{\mathrm{Im}}
\newcommand{\Tor}{\mathrm{Tor}}
\newcommand{\ad}{\mathrm{ad}}
\newcommand{\End}{\operatorname{End}}
\newcommand{\Ker}{\operatorname{Ker}}
\newcommand{\g}{\mathfrak{g}}
\maketitle
	
\noindent\rule{15cm}{0.5pt}
\textbf{Abstract} We study the symmetries of harmonic maps valued in a principal $G$-bundle $\pi\colon P\to M$ endowed with a $G$-invariant Riemannian metric $\widehat g$ (i.e., a Kaluza--Klein metric), and their role in the generalized Lorentz equation for generalized magnetic maps. We show that this interplay is governed by the adjoint symmetries; that is, by $G$-invariant vertical $\widehat g$-Killing vector fields, which we first characterize in terms of the principal connection $\omega$ and the metric $g_{\mathrm{ad}}$ on the adjoint bundle naturally induced by $\widehat g$. This characterization leads us to consider maximally adjoint-symmetric Kaluza--Klein metrics, for which the Lie algebra of $G$-invariant vertical Killing fields has maximal dimension. We prove that this maximality condition holds if and only if $\omega$ is a central connection whose holonomy is contained in the centralizer $H$ of the identity component of $G$, and $G$ has compact Lie algebra $\mathfrak g$. Furthermore, we prove that if $P$ admits such a metric, then it belongs to a whole family of maximally adjoint-symmetric Kaluza--Klein metrics on $P$ parametrized by $ \mathcal A_H(P)\times C^\infty(M,\mathrm{Met}(\mathfrak g)^{\ad}) \times \mathrm{Met}(M).$ Within this parametrization, the metrics for which the fibers are totally geodesic correspond precisely to those determined by locally constant maps in $\mathrm{LC}(M,\mathrm{Met}(\mathfrak g)^{\ad})$. We also show that maximally adjoint-symmetric metrics exhibit a higher-dimensional version of the so-called ``Kaluza--Klein miracle for symmetries'': the generalized Lorentz equations for generalized magnetic maps can be expressed
in terms of the conserved currents arising from Noether's theorem. Finally, we investigate principal fiber bundles with  structure groups $U(m)$ and $SU(m)$, obtaining necessary topological conditions for the existence of maximally adjoint-symmetric metrics in terms of the Chern classes of $P$. We apply these conditions to the complex and quaternionic Hopf fibrations, proving the existence of such metrics in the complex case and their non-existence in the quaternionic case.
        \\ \\
		\let\thefootnote\relax\footnotetext{Research partially supported by grant 18 K316-463AC01 of the Universidad de Salamanca.
			
		}\noindent
		\textbf{\textit{2020 Mathematics Subject Classification.}}      53C43, 53Z05.\\
		\textbf{\textit{Keywords}}: \textit{Harmonic maps; conservation law; adjoint symmetries; Kaluza-Klein harmonic maps; Hopf fibrations.}
	
\noindent\rule{15cm}{0.4pt}

\section{Introduction}
In a previous paper \cite{BLATP}, we studied harmonic maps whose target space is a principal $G$-bundle $\pi\colon P\to M$ endowed with a Kaluza--Klein metric $\widehat g$, that is, a $G$-invariant Riemannian metric. Such a metric is entirely determined by a principal $G$-connection $\omega$ on $P$, a Riemannian metric $g_{\ad}$ on the adjoint bundle $\ad P$, and a Riemannian metric $\overline g$ on the base manifold $M$, see Theorem \ref{teo:metricas-fibrado-adjunto}. We showed that the resulting harmonic maps, which we call Kaluza--Klein harmonic maps, provide a framework for generalized magnetic maps. These maps naturally extend the notion of magnetic geodesics to higher-dimensional source manifolds and arbitrary gauge groups.

Let us recall that, according to the general theory developed by J. Eells and J. H. Sampson in \cite{eells1964harmonic}, if $(N,g)$ is a Riemannian manifold, then Kaluza--Klein harmonic maps
$
\widetilde\Phi\colon (N,g)\longrightarrow (P,\widehat g)
$
are precisely the critical points of the variational problem defined by the corresponding Dirichlet energy functional. Equivalently, $\widetilde\Phi$ is a Kaluza--Klein harmonic map if and only if its tension field vanishes,
$
\tau(\widetilde\Phi)=0.
$

The original work of Th.~Kaluza \cite{kaluza2018unification} and O. Klein \cite{klein1926quantentheorie}, when expressed in the framework of modern differential geometry, shows that Kaluza--Klein harmonic maps $\widetilde\gamma$ from an interval $N=I$ into a principal $U(1)$-bundle $P$ over a spacetime $M$ are precisely the geodesics of the five-dimensional manifold $P$. In other words,
$
\tau(\widetilde\gamma)
=\nabla^P_{\dot{\widetilde\gamma}}\dot{\widetilde\gamma}
=0,
$
and their projections $\gamma=\pi\circ\widetilde\gamma$ onto the four-dimensional spacetime $M$ satisfy the equations of motion of a particle in an external electromagnetic field. This theory was subsequently extended locally to non-Abelian gauge groups along the spacetime directions by R. Kerner \cite{kerner1968generalization}. Later, S. K. Wong \cite{Wong} provided a complete set of equations, including the fiber directions, for the structure group $SU(2)$. Several authors have since obtained generalizations of Wong's equations to arbitrary Lie groups, and R. Montgomery \cite{Montgomery} proved that these equations are equivalent to the Euler--Lagrange equations for Kaluza--Klein geodesics. This theory has recently attracted renewed interest in connection with the Standard Model of particle physics; see, for instance, \cite{baptista2025test} and the references therein.

Some authors refer to this original result of Kaluza and Klein for a principal $U(1)$-bundle as the “Kaluza–Klein miracle for the equations of motion”, whereby free motion, represented by a geodesic on the total space $(P,\widehat g)$, projects down to the base  $(M,\overline g)$ as the Lorentz equation governing the motion of a charged particle in a magnetic field. To further understand the significance of this result, it is useful to examine the corresponding equations for a general Lie group $G$. The Euler--Lagrange equations for a geodesic $\widetilde\gamma$ on a principal $G$-bundle $P$ endowed with a Kaluza--Klein metric $\widehat g$, as obtained in \cite[Proposition 1, Example 1]{BLATP}, are
\begin{align}\label{eq:Euler-Lagrange}
\nabla^M_{\dot{\gamma}}\dot{\gamma}
=-\sum_{a=1}^{k}
\widetilde\gamma^{\#}
\widehat{g}(
\widetilde\gamma^{\#}\widetilde{\boldsymbol{\xi}}_a,
\dot{\widetilde{\gamma}})
\mathscr{F}^{a}_{\omega}(\dot{\gamma})
-\pi_{*}[
\bm{T}(\dot{\widetilde{\gamma}},\dot{\widetilde{\gamma}})],\qquad
\delta^{(\nabla^{N}, \widetilde\gamma^*{\nabla}^{P,\mathcal{V}})}
(\widetilde{\gamma}^{*}\omega)
=\omega[\Tr_{g}(\widetilde{\gamma}^{*}\bm{T})].
\end{align}
Here $\gamma=\pi\circ\widetilde\gamma$, and
$\{\widetilde{\boldsymbol{\xi}}_a\}_{a=1}^k$ is a finite collection of $G$-invariant vertical vector fields on $P$, defined by smooth, Lie-algebra-valued, $G$-equivariant maps
$\boldsymbol{\xi}_a\in C^\infty(P,\mathfrak g)^G$.
Moreover,
$
\mathcal F_\omega
=\sum_{a=1}^k\mathcal F^a_\omega\otimes
\widetilde{\boldsymbol{\xi}}_a
$
is the Lorentz strength endomorphism, and $\bm T$ is O'Neill's tensor, which describes the second fundamental forms of the fibers of $\pi$.

If every $\widetilde{\boldsymbol{\xi}}_a$ is a $\widehat g$-Killing vector field, then it is a Jacobi field along the geodesic $\widetilde\gamma$, hence every
\[
\bm{\kappa}_a:=
-\widetilde\gamma^{\#}
\widehat g(
\widetilde\gamma^{\#}\widetilde{\boldsymbol{\xi}}_a,
\dot{\widetilde\gamma})
\]
is constant along $\widetilde\gamma$, and the generalized Lorentz equation becomes
\begin{align}\label{eq:Lorentz-equation-with-charges}
\nabla^M_{\dot{\gamma}}\dot{\gamma}
=\sum_{a=1}^k
\bm{\kappa}_a\cdot
\mathscr{F}^a_{\omega}(\dot{\gamma})
-\pi_{*}[
\bm{T}(\dot{\widetilde{\gamma}},\dot{\widetilde{\gamma}})].
\end{align}
In the physics literature, $\bm{\kappa}_a$ and $\mathscr{F}^a_\omega$ are respectively called the $\boldsymbol{\xi}_a$-color charge-to-mass ratio and the generalized $\boldsymbol{\xi}_a$-color Lorentz force. The latter describes the force that the particle experiences through its interaction with the gauge field, namely, the principal $G$-connection $\omega$. The remaining term,
$
-\pi_{*}[
\bm{T}(\dot{\widetilde{\gamma}},\dot{\widetilde{\gamma}})],
$
is a geometric force arising from the Riemannian geometry of the fibers. It vanishes precisely when the fibers are totally geodesic, which is the situation considered originally by Kaluza and Klein. The fact that the generalized Lorentz equation (\refeq{eq:Lorentz-equation-with-charges}) can be expressed in terms of the conserved quantities $\bm{\kappa}_a$ will be  called the ``Kaluza-Klein miracle for symmetries''. 
 
 One of the main goals of this paper is to investigate whether these ``Kaluza--Klein miracles'' persist for higher-dimensional initial manifolds and arbitrary gauge groups.

Regarding the equations of motion along the base manifold, these  were obtained in our previous paper \cite[Proposition 12]{BLATP}. If
$
\widetilde{\Phi}\colon (N,g)\longrightarrow(P,\widehat g)
$
is a map and $\Phi=\pi\circ\widetilde\Phi$, we will see in Proposition \ref{pro:Lorentz-strength}, that the ``Kaluza-Klein miracle for the equations of motion" continues to hold and  the generalized Lorentz equation is 
\begin{align}\label{eq:Gen-Lorentz}
\tau(\Phi)
={}-\sum_{a=1}^k
[\Phi^*(\mathscr{F}_\omega^a)]
\bigl(
p_g^{-1}(
\widetilde\Phi^*[p_{\widehat g}(
\widetilde{\boldsymbol{\xi}}_a)])
\bigr)-\pi_{*}\left(
\Tr_g[
\widetilde{\Phi}^{*}\bm{T}]
\right),
\end{align}
where each $\widetilde{\boldsymbol{\xi}}_a$ is a $G$-invariant vertical vector field.

In the original situation considered by Kaluza and Klein, where the initial manifold is an interval and the variational problem concerns geodesic curves on a $U(1)$-bundle, the Dirichlet variational problem is a mechanical problem. For an initial Riemannian manifold $(N,g)$ of dimension $n>1$, however, the Dirichlet variational problem belongs to the realm of                                              classical field theory. Accordingly, conservation laws yield not conserved constants but conserved currents: $(n-1)$-forms with vanishing $g$-codifferential, or, equivalently, $g$-divergence-free vector fields. In Theorem \ref{teo:simetrias-infintesimales-e-invariantes-Noether}, we show that the product of the Lie groups of isometries of the initial and target Riemannian manifolds acts by infinitesimal symmetries of this variational problem. We also obtain an explicit expression for the associated Noether invariants.

When we apply this framework to the Dirichlet variational problem with target a Kaluza--Klein principal $G$-bundle, we  establish in Theorem \ref{teo:simetrias-infintesimales-e-invariantes-Noether-fibrados-Kaluza-Klein} that if a $G$-invariant vertical vector field $\widetilde{\boldsymbol{\xi}}$ is a $\widehat g$-Killing vector field, then it defines an infinitesimal symmetry of the Dirichlet variational problem which is called an \emph{adjoint symmetry} since it gets dentified with a section of the adjoint bundle $\ad P\longrightarrow  M$. Moreover, if
$
\widetilde\Phi\colon(N,g)\longrightarrow(P,\widehat g)
$
is a harmonic map, the conserved current associated with this symmetry, defined by the corresponding Noether invariant, is represented by the $g$-divergence-free vector field
\[
\bm K:=
p_g^{-1}\left[
\widetilde\Phi^*
\bigl(p_{\widehat g}(\widetilde{\boldsymbol{\xi}})\bigr)
\right].
\]
If every $\widetilde{\boldsymbol{\xi}}_a$ appearing in  (\ref{eq:Gen-Lorentz}) is an adjoint symmetry, then it follows that  the generalized Lorentz equation can be expressed in terms of the conserved currents $\bm K_a$ and  thus the ``Kaluza--Klein miracle for symmetries'' extends to higher-dimensional initial manifolds. The conserved currents $\bm K_a$ are the higher-dimensional counterparts of the conserved charges $\bm\kappa_a$ in (\ref{eq:Lorentz-equation-with-charges}).  Notice that the condition ensuring this extension of the miracle  depends only on the underlying Kaluza--Klein principal $G$-bundle
$
\pi\colon(P,\widehat g)\longrightarrow(M,\overline g),
$
and not on the particular harmonic map $\widetilde\Phi$ considered.

Having identified the precise meaning of the higher-dimensional ``Kaluza--Klein miracle for symmetries'', we now seek conditions ensuring that all the invariant vertical vector fields appearing in equation (\ref{eq:Gen-Lorentz}) are adjoint symmetries; that is, they are $\widehat g$-Killing vector fields.

The first step is the characterization of such fields. In Theorem \ref{teo:Killing-vector-fields}, we prove the following result. Let $\omega$ be the principal connection associated with $\widehat g$, and, for every $p\in P$, let $\beta_p\in\mathrm{Met}(\mathfrak g)$ denote the inner product defining $(g_{\ad})_{\pi(p)}$; see Theorem \ref{teo:metricas-fibrado-adjunto}.

\begin{teo*}[I]
A $G$-invariant vertical vector field $\widetilde{\boldsymbol{\xi}}$ is a $\widehat g$-Killing vector field if and only if:
\begin{enumerate}
\item $\beta_p$ is $\ad_{\boldsymbol{\xi}(p)}$-invariant for every $p\in P$;
\item $\boldsymbol{\xi}$ is a covariantly constant section of the adjoint bundle $\ad P$, that is,
$\nabla^\ad\boldsymbol{\xi}=0$, where $\nabla^\ad$ is the connection induced on $\ad P$ by $\omega$.
\end{enumerate}
\end{teo*}

This result shows that the existence of invariant vertical Killing fields is governed entirely by conditions on $\omega$ and $\beta$.

The dimension of the space
$
H^0(M,\ad P)^{\nabla^\ad}
$
of covariantly constant sections of the adjoint bundle is bounded above by $\dim\mathfrak g$, since these sections belong to the invariant subspace of the natural representation of the holonomy group of $\nabla^\ad$; see Proposition \ref{pro:dimension-covariantemente-constantes}. Consequently, the space $\mathfrak R(P,\widehat g)$ of $G$-invariant vertical $\widehat g$-Killing vector fields satisfies
\[
\dim\mathfrak R(P,\widehat g)
\leq
\dim H^0(M,\ad P)^{\nabla^\ad}
\leq
\dim\mathfrak g.
\]
In this paper, we focus on the case in which the upper bound is attained, namely,
$
\dim\mathfrak R(P,\widehat g)=\dim\mathfrak g.
$
We call such a metric a maximally adjoint-symmetric Kaluza--Klein metric. The cases in which the dimension is strictly smaller can be treated by similar methods.

Thus, in the setting considered here, the ``Kaluza--Klein miracle for symmetries'' is equivalent to the existence of a maximally adjoint-symmetric Kaluza--Klein metric. Our main objectives are to determine the conditions under which such a metric exists and, when it does, to parametrize the family of all such metrics. In view of Theorem I, the existence problem amounts to identifying the conditions that the connection \(\omega\) and the fiber metric \(\beta\) must satisfy.

The results of this paper are organized around three main achievements. First, we characterize the $G$-invariant vertical Killing vector fields, i.e. the adjoint symmetries, of a Kaluza--Klein metric and identify the geometric conditions under which their space attains the maximal possible dimension. Second, we establish a necessary topological criterion for the existence of such metrics, showing that maximal adjoint symmetry is equivalent to the triviality of the holonomy of the adjoint connection and, in turn, to the existence of a reduction of the structure group to $H=C_G(G^\circ)$. Third, we provide an explicit parametrization of the connections and Kaluza--Klein metrics satisfying this maximal symmetry condition. These results culminate in a higher-dimensional formulation of the ``Kaluza--Klein miracle for symmetries'', in which the conserved quantities associated with adjoint symmetries are replaced by conserved currents arising from Noether's theorem.

We begin analyzing the conditions on $\omega$. The first key step, proved in Theorem \ref{teo:connections-central-holonomy}, is as follows.

\begin{teo*}[II]
Let $\pi:P\longrightarrow M$ be a principal $G$-bundle endowed with a principal connection $\omega$, and assume that $M$ is connected. Then
\[
\dim H^0(M,\ad P)^{\nabla^\ad}=\dim\mathfrak g
\]
if and only if $(\ad P,\nabla^\ad)$ has trivial holonomy. In particular, it is a flat, parallelizable vector bundle. This condition is equivalent to requiring that the holonomy of $\omega$ be contained in the kernel of the adjoint representation
$
\Ad\colon G\longrightarrow\Aut(\mathfrak g).
$
In particular, $\omega$ is then a central connection, that is,
$
\widehat\Omega^\omega\in
\Omega^2(P,Z(\mathfrak g)).
$
\end{teo*}

Once the existence condition has been identified, our next goal is to parametrize the compatible connections. Thus, determining all maximally adjoint-symmetric Kaluza--Klein metrics on a principal $G$-bundle $P$ requires, in particular, parametrizing the space $\mathcal A_H(P)$ of central connections on $P$ whose holonomy is contained in
$
H=\ker(\Ad)=C_G(G^\circ),
$
the centralizer of the identity component $G^\circ$. We obtain the following parametrization in Theorem \ref{teo:central-connections}.

\begin{teo*}[III]
The space $\mathcal A_{\mathfrak z}(P)$ of central connections on a principal $G$-bundle
$\pi:P\longrightarrow M$ admits an affine parametrization
\[
\phi\colon
\Omega^1(M,Z(\ad P))
\times\mathcal A_{\mathrm{flat}}(P_{\Ad})
\xrightarrow{\sim}
\mathcal A_{\mathfrak z}(P),
\]
where
$
Z(\ad P)=P\times_{\Ad}Z(\mathfrak g)
$
is the central adjoint bundle of $P$, and
$\mathcal A_{\mathrm{flat}}(P_{\Ad})$ is the space of flat connections on the principal adjoint bundle $P_{\Ad}$ associated with $P$. This is the principal $\Ad(G)$-bundle defined by
$
P_{\Ad}=P/C_G(G^\circ)\longrightarrow M.
$
\end{teo*}

The preceding parametrization describes all central connections. For the existence of maximally adjoint-symmetric metrics, however, we need the stronger holonomy condition in Theorem II. Accordingly, in Theorem \ref{teo:parametrizacion-conexiones-centrales-holonomia-H}, we establish the following refinement.

\begin{teo*}[IV]
The space $\mathcal A_H(P)$ of central connections on a principal $G$-bundle
$\pi:P\longrightarrow M$ whose holonomy is contained in $H$ admits an affine parametrization
\[
\phi_H\colon
\Omega^1(M,Z(\ad P))
\times\mathcal A_0(P_{\Ad})
\xrightarrow{\sim}
\mathcal A_H(P),
\]
where
$
\mathcal A_0(P_{\Ad})
\subset\mathcal A_{\mathrm{flat}}(P_{\Ad})
$
is the space of flat connections with trivial holonomy.
\end{teo*}

It follows that
$
\mathcal A_H(P)\neq\varnothing
$ if and only if $
\mathcal A_0(P_{\Ad})\neq\varnothing.
$
This equivalence leads to the following topological characterization, which identifies the conditions that the principal $G$-bundle $P$ must satisfy for the existence of a connection compatible with a maximally adjoint-symmetric Kaluza--Klein metric. It is established in Theorem \ref{teo:caracerizattion-connections-with-maximal-covarantly-constant-sections}.

\begin{teo*}[V]
Let $\pi\colon P\to M$ be a principal $G$-bundle over a connected manifold, and let $H=C_G(G^\circ)$. The following conditions are equivalent:
\begin{enumerate}
\item $P$ admits a connection $\omega$ such that
$
\dim H^0(M,\ad P)^{\nabla^\ad}
=\dim\mathfrak g.
$
\item $P$ admits a central connection whose holonomy is contained in $H$.
\item $P_{\Ad}$ admits a flat connection with trivial holonomy.
\item $P_{\Ad}$ is a trivializable principal $\Ad(G)$-bundle.
\item $P$ admits a reduction of its structure group to $H$.
\end{enumerate}
\end{teo*}

Thus, the existence of a maximally adjoint-symmetric Kaluza--Klein metric requires the following purely topological condition: the principal adjoint bundle $P_{\Ad}$ must be trivializable. This section ends with several holonomy  criterions for central connections expressed in Theorem \ref{thm:holonomycentralizer} and Corollaries \ref{cor:simplyconnected} \ref{cor:trivial-adjoint-group}, \ref{cor:necessarypi0}. 

We now turn to the conditions on the metric $g_{\ad}$. We first prove in Theorem \ref{teo:Kaluza-Klein-total-invariant}  that the maximal dimension of $\mathfrak R(P,\widehat g)$ requires that $g_\mathrm{ad}$ is described by an $\mathrm{ad}$-invariant map and in Corollary \ref{cor:simetria-maxima-si-G-tiene-grupo adjunto-trivial} we show that maximality is attained for every metric whenever $G$ has trivial adjoint group. The general situation is described by the following result, proved in Theorem \ref{teo:estructura-metricas-alg-Lie}.

\begin{teo*}[VI]
Let $\pi:(P,\widehat g)\longrightarrow(M,\overline g)$ be a Kaluza--Klein principal $G$-bundle, with
$
\widehat g=\Psi^{-1}(\omega,\beta,\overline g),
$
and suppose that
$
\dim\mathfrak R(P,\widehat g)=\dim\mathfrak g.
$
Then the following statements hold:
\begin{enumerate}
\item The Lie algebra $\mathfrak g$ is compact and admits a decomposition
\[
\mathfrak g
=Z(\mathfrak g)\oplus[\mathfrak g,\mathfrak g]
=Z(\mathfrak g)\oplus\mathfrak g_1
\oplus\cdots\oplus\mathfrak g_r,
\]
where each $\mathfrak g_i$ is a simple Lie algebra.

\item The space $\mathrm{Met}(\mathfrak g)^{\ad}$ of positive-definite $\ad$-invariant inner products on $\mathfrak g$ is
\[
\mathrm{Met}(\mathfrak g)^{\ad}
=
S^2_+(Z(\mathfrak g)^*)
\times
\mathbb R^+\cdot B_1
\times\cdots\times
\mathbb R^+\cdot B_r,
\]
where $S^2_+(Z(\mathfrak g)^*)$ is the open convex cone of positive-definite inner products on $Z(\mathfrak g)$, and, for each $1\leq i\leq r$,
$
B_i=-K_i
$
is the negative of the Killing form of $\mathfrak g_i$.
\end{enumerate}

Moreover, there is a global parallelization
$
\mathbf P\colon
M\times S^2(\mathfrak g^*)
\xrightarrow{\sim}
S^2((\ad P)^*).
$
Under this parallelisation, the space of metrics $g_{\ad}$ on $\ad P$ for which
$
\widehat g=\Psi^{-1}(\omega,g_{\ad},\overline g)
$
satisfies
$
\dim\mathfrak R(P,\widehat g)=\dim\mathfrak g
$
is identified with
\[
C^\infty\bigl(
M,S^2_+(Z(\mathfrak g)^*)\times(\mathbb R^+)^r
\bigr)
\simeq
C^\infty(M,\mathrm{Met}(\mathfrak g)^{\ad})
\xrightarrow[\sim]{\mathbf P}
\Gamma\bigl(M,[\mathrm{Met}(\ad P)]^{\ad}\bigr).
\]
Among these metrics, those for which the fibers of $\pi$ are totally geodesic, that is, $\bm T=0$, are precisely those arising from locally constant maps. Equivalently, on each connected component of $M$, they are given by
$
\mathbf P(\mathrm{Met}(\mathfrak g)^{\ad}).
$
\end{teo*}

Combining the preceding results, we get an explicit parametrization of the space $\mathrm{Met}_{KK}(P,\mathfrak g)$ of all Kaluza--Klein metrics on $P$ with maximal adjoint symmetry. More precisely, Theorem \ref{teo:parametrizacion-metricas-Kaluza-Klein-con-simetria-maximal} identifies the space of such metrics as follows. Recall the natural bijection
\begin{align*}
\Psi:\mathrm{Met}_{KK}(P)
&\overset{\sim}{\longrightarrow}
\mathcal A(P)\times
C^\infty(P,\mathrm{Met}(\mathfrak g))^G
\times\mathrm{Met}(M),\\
\widehat g
&\longmapsto
(\omega,\beta,\overline g).
\end{align*}
Provided that a maximally adjoint-symmetric metric exists, then we get an induced identification
\[
\Phi\colon\mathrm{Met}_{KK}(P,\mathfrak g) \xrightarrow{\sim}  \mathcal A_H(P)
\times
C^\infty(M,\mathrm{Met}(\mathfrak g)^{\ad})
\times
\mathrm{Met}(M).
\]
Here the connection factor is parametrized as in Theorem IV. Furthermore, the subspace of these metrics for which the fibers of $\pi$ are also totally geodesic, that is, $\bm T=0$, corresponds to replacing
$
C^\infty(M,\mathrm{Met}(\mathfrak g)^{\ad})
$
with its subspace of locally constant maps,
$
\mathrm{LC}(M,\mathrm{Met}(\mathfrak g)^{\ad}).
$

Finally, we obtain the higher-dimensional version of the ``Kaluza--Klein miracle for symmetries''  in Theorem \ref{teo:Kaluza-Klein-miracle}.

\begin{teo*}[VII]
Let $\pi:(P,\widehat g)\longrightarrow(M,\overline g)$ be a Kaluza--Klein principal $G$-bundle, with
$
\widehat g=\Psi^{-1}(\omega,\beta,\overline g),
$
and suppose that
$
\dim\mathfrak R(P,\widehat g)=\dim\mathfrak g.
$
Then the central adjoint bundle $Z(\ad P)$ admits a $\nabla^\ad$-parallel frame
$
\mathcal R=
\{\boldsymbol{\zeta}_1,\ldots,\boldsymbol{\zeta}_c\}.
$
Moreover, for any harmonic map
$
\widetilde\Phi:(N,g)\longrightarrow(P,\widehat g),$  with
$\Phi=\pi\circ\widetilde\Phi,
$
the generalized Lorentz equation takes the form
\[
\begin{aligned}
\tau(\Phi)
={}-\sum_{a=1}^c
[\Phi^*(\mathscr F_\omega^a)]
\bigl(
\bm K_a
\bigr)-\pi_*\left(
\Tr_g[
\widetilde\Phi^*\bm T]
\right),
\end{aligned}
\]
where the $g$-divergence-free vector field
\[
\bm K_a
=
p_g^{-1}\left(
\widetilde\Phi^*[
p_{\widehat g}(\widetilde{\boldsymbol{\zeta}}_a)]
\right)
\in\mathfrak X(N)
\]
represents the conserved current along $\widetilde\Phi$ defined by the Noether invariant associated with the $G$-invariant vertical $\widehat g$-Killing vector field
$
\widetilde{\boldsymbol{\zeta}}_a
\in\mathfrak X^{\mathcal V}(P)^G.
$
Furthermore, each Faraday $2$-form $\Omega_\omega^a$ is closed:
$
d\Omega_\omega^a=0.
$
\end{teo*}

These results show that the ``Kaluza--Klein miracle for symmetries'' extends to higher-di\-men\-sional initial manifolds and gauge fields associated with arbitrary Lie groups $G$. They also reveal two important restrictions on this phenomenon. First, the Lie algebra of $G$ must be compact, as established in Theorem VI. Second, the conserved-current formulation is governed by the center $Z(\mathfrak g)$ of the Lie algebra, as shown in Theorem VII. The relevant subgroup of $G$ is the centralizer $C_G(G^\circ)$ of its identity component, rather than, in general, the center of $G$ itself. The original situation studied by Kaluza and Klein corresponds to the completely abelian case $G=U(1)$.

A further consequence of our results is a complete description of the Kaluza--Klein metrics that have the ``miracle'' property for symmetries. In particular, we prove that whenever one such metric exists on a principal bundle, it belongs to a whole family of metrics with the same property and Theorem \ref{teo:parametrizacion-metricas-Kaluza-Klein-con-simetria-maximal} provides an explicit parametrization of them. We also identify explicitly the subspace of these metrics for which the fibers are totally geodesic.

We finish the paper by applying our general results to study several examples. In particular, we investigate the principal bundles with  structural groups $U(m)$ and $SU(m)$, obtaining necessary topological conditions for the existence of maximally adjoint-symmetric metrics in terms of the Chern classes of $P$. We apply these conditions to the complex and quaternionic Hopf fibrations, proving the existence of maximally adjoint-symmetric Kaluza-Klein metrics in the complex case and their non-existence in the quaternionic case.

\noindent
\emph{Conventions:} All manifolds considered in this paper are $C^\infty$-smooth, paracompact and Hausdorff.

\section{Harmonic maps into Kaluza-Klein principal bundles}\label{sec:Dirichlet-energy-harmnic-maps}\label{sec:Harmonic-maps-into-principal-bundle}

In order to study the Noether invariants of harmonic maps into Kaluza-Klein principal bundles, one needs to start by briefly recalling the main results regarding these geometric objects which at the same time will help us to fix our notations, for a thorough exposition see \cite{BLATP}.
\subsection{The Dirichlet energy functional and harmonic maps}
\begin{De}\label{de:Dirichlet-energy}
Let $(N,g)$ and $(M,\overline{g})$ be two Riemannian manifolds of dimensions $n$ and $m$, respectively. We assume that $(N,g)$ is oriented and denote its Riemannian volume element $\Vol_{g}$. A smooth map $\Phi: N\longrightarrow M$ is called harmonic if it is a critical point of the Dirichlet energy functional
$$E_{g,\bar g}\colon C^\infty(N,M)\to\mathbb R$$
defined by 
\begin{align}\label{ine}
    E_{g,\bar g}(\Phi) &= \frac{1}{2}\int_{N}\|d\Phi\|_{g,\overline g}^{2}\Vol_{g},
\end{align}
where  $\|d\Phi\|_{g,\overline g}$ is the Hilbert-Schmidt norm of the tangent map $d\Phi:=\Phi_{*}: TN\longrightarrow TM$. That is, $\frac{1}{2}\|d\Phi\|_{g,\overline g}^2\in C^\infty(N)$ is the function defined on $x\in N$  by the energy of the tangent linear map $d_x\Phi$:  $$\frac{1}{2}\|d\Phi\|_{g,\overline g}^2(x)=\mathcal{E}_{g,\overline{g}}(\Phi)(x):=\mathcal E_{g_x,\bar g_{\Phi(x)}}(d_x\Phi)=\frac{1}{2}\Tr_{g_x}((\Phi^*\overline g)_x)=\frac{1}{2}[\Tr_{g}(\Phi^*\overline g)](x).$$\
\end{De}

We denote by $\nabla^{N}$ and $\nabla^{M}$ the Levi-Civita connections of $(N,g)$ and $(M,\bar g)$, respectively. For a map $\Phi\colon N\to M$, let $\nabla$ be the connection  on  $T^{*}N\otimes\Phi^{*}TM$ induced by $\nabla^{N}$ and $\Phi^*\nabla^{M}$. The second fundamental form of $\Phi$ is the symmetric tensor $\mathrm{II}_{\Phi}\in\Gamma(N,S^2(T^*N)\otimes\Phi^*TM)$ given by
\begin{align}
    \mathrm{II}_{\Phi}(D_{1},D_{2}):=[\nabla (d\Phi)](D_{1},D_{2}) &=(\Phi^*\nabla^{M})_{D_{1}}\Phi_{*}(D_{2})-\Phi_{*}(\nabla^{N}_{D_{1}}D_{2}),\quad D_{1}, D_{2}\in\mathfrak{X}(N).
\end{align}
The tension field of $\Phi$ is the vector field $\tau(\Phi)\in\Gamma(N,\Phi^{*}TM)$ given by the $g$-trace of $\mathrm{II} _{\Phi}$ , that is
\begin{align}\label{mnn} 
    \tau(\Phi) &=\Tr_g \mathrm{II} _{\Phi}=\sum_{r=1}^{n}[\nabla^{M}_{\Phi_{*}(U_{r})}\Phi_{*}(U_{r})-\Phi_{*}(\nabla^{N}_{U_{r}}U_{r})],
\end{align}
where $\{U_{r}\}_{r=1,\ldots,n}$ is a $g$-orthonormal frame of vector fields on $N$.
\begin{De}
     A smooth map $\Phi: (N,g)\longrightarrow (M,\overline{g})$  is said to be harmonic if 
     \begin{align*}
          \left.\frac{dE_{g,\overline g}(\Phi_{s})}{ds}\right|_{s=0}=0.
     \end{align*}
     for all compactly supported smooth variations $\{\Phi_{s}\}_{s\in I}$ of $\Phi$. We denote by $\mathbf{Har}((N,g),(M,\overline{g}))$ the set of all harmonic maps from $(N,g)$ to $(N,\overline g)$.
\end{De}

One has the following key result, see \cite{eells1964harmonic}.
\begin{thm}\label{thm:primera-variacion}
    Let $\Phi: (N,g)\longrightarrow (M,\overline{g})$ be a smooth map. For any compactly supported smooth variation $\{\Phi_{s}\}_{s\in I}$ of $\Phi$, the first variation of the energy functional $E_{g,\bar g}$ is given by
\begin{align*}
    \frac{d}{ds}E_{g,\bar g}(\Phi_{s}){\Big|_{s=0}} &= -\int_{N}\overline{g}(\tau(\Phi),\overline{\bm{\eta}})\Vol_{g},
\end{align*}
    with $\overline{\bm{\eta}}=\frac{d\Phi_{s}}{d s\ }{\Big|_{s=0}}\in \Gamma_c(N,\Phi^{*}TM)$ the variation field of $\Phi$. Thus, $\Phi$ is harmonic if and only if $\tau(\Phi)=0$.
\end{thm}

\subsection{
Kaluza-Klein metrics on principal bundles}

   \begin{De}Let $\pi: P\longrightarrow M$ be a principal G-bundle. A Kaluza-Klein metric on $P$ is a Riemannian metric $\widehat{g}$ which is $G$-invariant. We denote by $\mathrm{Met}_{KK}(P)$ the space of Kaluza-Klein metrics on $P$.  
\end{De}
One has the following well known result, see for instance  \cite[Section 3]{BLATP}.
\begin{thm}\label{teo:metricas-fibrado-adjunto}
    Let $\pi: P\longrightarrow M$ be a principal $G$-bundle and $\Aut(P)$ its group of $G$-equivariant diffeomorphisms. There is a natural $\Aut(P)$-equivariant isomorphism
\begin{eqnarray*}
\Psi:\mathrm{Met}_{KK}(P) &\overset{\sim}{\longrightarrow} & \mathcal{A}(P)\times C^\infty(P,\mathrm{Met}(\mathfrak g))^G\times \mathrm{Met}(M)  \\ 
\widehat{g}\quad &\longmapsto & \quad (\omega,\quad \quad\quad\quad  \quad\beta,\quad \quad \quad\quad\quad \overline{g})
\end{eqnarray*} 
 where $\mathcal A(P)$ is the space of connections on $P$, $C^\infty(P,\mathrm{Met}(\mathfrak g))^G$ is the space of $G$-equivariant maps with values on the Lie algebra $\mathfrak g$ of $G$ that gets naturally identified with the space of Riemannian metrics $\mathrm{Met}(\ad P)$ on the adjoint bundle  of $P$ and $\mathrm{Met}(M)$ is the space of Riemannian metrics on $M$. Moreover,   the inverse isomorphism is given by \begin{align*}
    \widehat{g} &:=\Psi^{-1}(\omega,\beta,\overline{g})=(\omega^{*}\beta)^{\mathcal{V}}+\pi^{*}\overline{g},
\end{align*}  where  for any $D_p,D'_p\in T_pP$ one has $(\omega^{*}\beta)^\mathcal{V}_{p}(D_{p},D'_{p}):=\beta_p(\widehat{\omega}_{p}(D_{p}),\widehat{\omega}_{p}(D'_{p}))$ and $\widehat\omega\in\Omega^1(P,\mathfrak g)$ is the connection $1$-form associated to $\omega$. 
\end{thm}

\subsection{Kaluza-Klein harmonic maps }

\setlength{\parindent}{0pt} Let us consider now  a principal $G$-bundle $\pi\colon P\to M$ and let $\widehat g=\Psi^{-1}(\omega,\beta,\overline g)\in\mathrm{Met}_{KK}(P)$ be a Kaluza-Klein metric on $P$. It follows that  $\pi\colon (P,\widehat g)\to (M,\overline g)$ is a Riemannian submersion, i.e the vertical $\mathcal V P$ and horizontal $\mathcal HP$ sub-bundles of $TP$ are $\widehat g$-orthogonal.  Given a Riemannian manifold $(N,g)$ let 
$\widetilde{\Phi}: N\longrightarrow P$, $\Phi: N\longrightarrow M$ be two smooth maps such that the following diagram of maps of Riemannian manifolds
\[\begin{tikzcd}\label{CO}
	(N,g) && (P,\widehat{g}) \\
	\\
	&& (M,\overline{g})
	\arrow["\widetilde{\Phi}", from=1-1, to=1-3]
	\arrow["\Phi"', from=1-1, to=3-3]
	\arrow["\pi", from=1-3, to=3-3]
\end{tikzcd}\]
is commutative, i.e., $\pi\circ\widetilde{\Phi}=\Phi$. The energy functional of $\widetilde{\Phi}$ is
 $E_{g,\hat g}(\widetilde{\Phi})= \frac{1}{2}\int_{N}\|d\widetilde{\Phi}\|_{g,\widehat g}^{2}\Vol_{g}$ and $\widetilde{\Phi}$ is harmonic if $\tau(\widetilde{\Phi})=0$. In a similar way the energy functional of $\Phi$
is $E_{g,\overline g}(\Phi)= \frac{1}{2}\int_{N}\|d\Phi\|_{g,\overline g}^{2}\Vol_{g}$.
Now, we want to establish the relationship between the tension fields of $\widetilde{\Phi}$ and $\Phi$.

For any vector field $D\in\X(P)$ we denote by $D^\mathcal{V}, D^\mathcal{H}$, respectively,  its vertical and horizontal components with respect to the connection $\omega$ associated to the $G$-invariant Riemannian metric $\widehat g$.

\begin{De}[O'Neill's Tensors \cite{o1966fundamental}]
 Let $\pi: (P,\widehat g)\to (M,\overline g)$ be a Kaluza-Klein principal $G$-bundle  and let $\nabla^{P}$ be the Levi-Civita connection of $\widehat{g}$. The fundamental $(2,1)$-tensors $\bm{A}$, $\bm{T}$ of $\pi$ are given, for arbitrary vector fields $D_{1},D_{2}$ on $P$ by 
 \begin{align}\label{tena}
     \bm{A}(D_{1},D_{2}) &=\big[\nabla^{P}_{D_{1}^{\mathcal{H}}}D_{2}^{\mathcal{V}}\big]^{\mathcal{H}}+\big[\nabla^{P}_{D_{1}^{\mathcal{H}}}D_{2}^{\mathcal{H}}\big]^{\mathcal{V}},
     \end{align}
     \begin{align}\label{tent}
     \bm{T}(D_{1},D_{2}) &=\big[\nabla^{P}_{D_{1}^{\mathcal{V}}}D_{2}^{\mathcal{H}}\big]^{\mathcal{V}}+[\nabla^{P}_{D_{1}^{\mathcal{V}}}D_{2}^{\mathcal{V}}]^{\mathcal{H}}.
 \end{align}

\end{De}

 One has that $\widetilde\Phi$ is a harmonic map, i.e. $\widetilde\Phi$ satisfies the Euler-Lagrange equation $\tau(\widetilde \Phi)=0$, if and only if it is horizontally and vertically harmonic, i.e
        $$[\tau(\widetilde{\Phi})]^{\mathcal{H}}=0  \quad \text{and} \quad
        [\tau(\widetilde\Phi{})]^{\mathcal{V}}=0.$$
        
    If $\pi: (P,\widehat{g})\longrightarrow (M,\overline{g})$ is a Kaluza-Klein principal $G$-bundle, then the $\widehat{g}$-vertical projection $\omega\in\Omega^{1}(P,\mathcal{V}P)$ is a principal connection and its curvature $2$-form $\widehat\Omega^\omega\in\Omega^2(P,\mathfrak g)$ is a basic $2$-form on $P$; that is, it is $G$-invariant and horizontal. It defines a $\mathcal V P$-valued $2$-form  $\Omega^\omega=R_\bullet\circ\widehat\Omega^\omega\in \Omega^2(P,\mathcal V P)$, with $R_\bullet$ the natural vector bundle isomorphism $R_\bullet\colon\mathfrak g_P\xrightarrow{\sim} \mathcal V P$, and one has$$\Omega^\omega(D_1,D_2)=-\omega([D_1^\mathcal{H},D_2^\mathcal{H}]),\quad D_1,D_2\in\X(P).$$
  There is a natural isomorphism of $\cin(M)$-modules, and  a $\cin(M)$-Lie algebra anti-isomorphism, between the spaces of sections of the adjoint bundle and of $G$-invariant vertical vector fields $$\widetilde{(-)}\colon \Gamma(M,\mathrm{ad} P)=\cin(P,\mathfrak g)^G\xrightarrow{\sim}\X^{\mathcal V}(P)^G$$that associates to $\boldsymbol{\nu}\in \cin(P,\mathfrak g)^G$ the $G$-invariant vector field $\widetilde{\boldsymbol{\nu}}\in \X^{\mathcal V}(P)^G$ given by $\widetilde{\boldsymbol{\nu}}_p:=[\boldsymbol{\nu}(p)]^*_p$. 

The polarity maps associated to the $\X^{\mathcal V}(P)$-valued $2$-form $\Omega^{\omega}$ and to the Kaluza-Klein metric $\widehat{g}=\Psi^{-1}(\omega,\beta,\overline g)$ define a $C^{\infty}(P)$-linear map $\mathscr{F}^{\omega}:\mathfrak{X}(P)\longrightarrow\mathfrak{X}(P)\otimes_{\cin(P)}\X^\mathcal{V}(P)$  given by $$\mathscr{F}^{\omega}=(p^{-1}_{\widehat{g}}\otimes\Id_{\mathfrak{g}})\circ p_{\Omega^{\omega}}\in T^{1}_{1}(P)\otimes_{\cin(P)}\X^\mathcal{V}(P).$$ \begin{De}\label{defi:Lorentz-endomorphism}
    The $\mathcal{V}P$-valued $(1,1)$-tensor field $\mathscr{F}^{\omega}$ is called the Lorentz endomorphism of the Kaluza-Klein principal $G$-bundle  $\pi:(P,\widehat{g})\longrightarrow(M,\overline{g})$. The curvature modified metric $\widehat g_{\mathscr{F}^\omega}$ is the $\mathfrak{X}^\mathcal{H}(P)$-valued $2$-covariant symmetric tensor field on $P$ given by $$\widehat g_{\mathscr{F}^\omega}(D_1,D_2)=\frac{1}{2}\left\{ \langle D_1^\mathcal{V},\mathscr{F}^\omega\rangle_{\mathcal VP}(D_2^\mathcal{H})+\langle D_2^\mathcal{V},\mathscr{F}^\omega\rangle_{\mathcal VP}(D_1^\mathcal{H})\right\},\quad D_1,D_2\in\mathfrak{X}(P).$$
\end{De}
For the proof of the following result see \cite[Theorems 5, 6]{BLATP}.    
 \begin{thm}
    	Let $\pi: (P,\widehat{g})\longrightarrow (M,\overline{g})$  be a Kaluza-Klein principal $G$-bundle such that $\widehat g=\Psi^{-1}(\omega,g_\ad,\overline g)$. A map $\widetilde{\Phi}: (N,g)\longrightarrow (P,\widehat{g})$ is horizontally harmonic if and only if $\Phi=\pi\circ\widetilde \Phi\colon (N,g)\longrightarrow (M,\overline{g})$ satisfies
    \begin{align}\label{eq:horizontal}
\tau(\Phi)&=-\pi_*\left(\Tr_{g}\big[\widetilde\Phi^{*}\widehat{g}_{\mathscr{F}^{\omega}}\big]\right)-\pi_{*}\left(\Tr_g\big[\widetilde{\Phi}^{*}\bm{T}\big]\right),
    \end{align} where $\widehat{g}_{\mathscr{F}^{\omega}}$ is the curvature modified metric obtained from the Lorentz endomorphism of $(P,\widehat g)$.
    On the other hand, $\widetilde\Phi$ is vertically harmonic if and only if \begin{align}\label{eq:vertical}
\delta^{(\nabla^{N},\widetilde\Phi^*\nabla^{P,\mathcal{V}})}(\widetilde{\Phi}^{*}\omega)=\omega\left(\Tr_g(\widetilde{\Phi}^{*}(\bm{T}))\right),
        \end{align} with $\delta^{(\nabla^{N},\widetilde\Phi^*\nabla^{P,\mathcal{V}})}$ the codifferential  defined on  $T^{*}N\otimes\widetilde{\Phi}^{*}(\mathcal{V}P)$ with respect to the Levi-Civita connection of $N$ and the pullback of the connection induced on the vertical bundle by the Levi-Civita connection of  $P$.
    \end{thm}

   The $\omega$-horizontal lift map $h\colon\mathfrak{X}(M)\longrightarrow \mathfrak{X}(P)$ gives an isomorphism of $C^{\infty}(M)$-modules between $\mathfrak{X}(M)$ and the basic vector fields $\mathfrak{X}_B(P)$ on $P$. Moreover, the $\cin(P)$-module of horizontal vector fields $\X^H(P)$ satisfies $\X^\mathcal{H}(P)=\cin(P)\otimes_{\cin(M)}\X_B(P)\simeq \cin(P)\otimes_{\cin(M)}\X(M)$.
\begin{De}
    Given a Kaluza-Klein principal $G$-bundle  $\pi:(P,\widehat{g})\longrightarrow (M,\overline{g})$, its Faraday form is the $\X^\mathcal{V}(P)^G$-valued $2$-form  $\Omega_{\omega}\in\Omega^{2}(M)\otimes_{\cin(M)}\X^\mathcal{V}(P)^G$ defined by $$\Omega_{\omega}(X_{1},X_{2})=\Omega^{\omega}(X^h_{1},X^h_{2})=-\omega([X^{h}_{1},X^{h}_{2}])=[X_{1},X_{2}]^h-[X^h_{1},X^h_{2}],\quad X_1,X_2\in\mathfrak{X}(M).$$    We also have a $\mathfrak{X}^\mathcal{V}(P)^G$-valued $(1,1)$-tensor field  $\mathscr{F}_{\omega}\in T^{1}_{1}(M)\otimes_{C^{\infty}(M)}\mathfrak{X}^{\mathcal{V}}(P)^G$ such that 
     \begin{align}\label{relacion}
         \langle V, \Omega_{\omega}\rangle_{\mathcal{V}P}(X_{1},X_{2})=\overline{g}(\langle V, \mathscr{F}_{\omega}\rangle_{\mathcal{V}P}(X_{1}),X_{2}),\quad V\in\mathfrak{X}(M), X_1,X_2\in\mathfrak{X}(M).
     \end{align} One says that $\Omega_\omega$, $\mathscr{F}_{\omega}$ are, respectively, the field strength $2$-form and the Lorentz strength endomorphism of the Kaluza-Klein principal $G$-bundle.
     \end{De}

If $B=\{\xi_1,\ldots,\xi_d\}$ is a basis of the Lie algebra, then one has $$\widehat \Omega^\omega=\sum_{a=1}^d\Omega^{\omega,a}\otimes\xi_a\in\Omega^2(P,\g)\quad \Longrightarrow\quad  \Omega^\omega=\sum_{a=1}^d\Omega^{\omega,a}\otimes\xi_a^*\in\Omega^2(P,\mathcal VP),$$ where the $\Omega^{\omega,a}\in\Omega^2(P)$ are horizontal $2$-forms over $P$. In general,  $\Omega^{\omega,a}$ is not $G$-invariant, and therefore it does not descend to $M$ and we do not have a direct expression for the Faraday $2$-form $\Omega_\omega$ in terms of the $\Omega^{\omega,a}$. However, if the Lie group $G$ has trivial adjoint group, $\Ad G=\Id_\g$, then $\xi_a^*$ is $G$-invariant. Since $\Omega^\omega$ is $G$-invariant, it follows that $\Omega^{\omega,a}$ is a basic $2$-form, whence it descends to $\Omega^a_\omega\in\Omega^2(M)$. Therefore, setting $\mathscr{F}^a_\omega=p_{\overline g}^{-1}\circ p_{\Omega^a_\omega}\in T^1_1(M)$,  one has $$\Omega_\omega=\sum_{a=1}^d\Omega_\omega^a\otimes\xi_a^*\in\Omega^2(M)\otimes_{\cin(M)}\X^\mathcal{V}(P)^G\quad \Longrightarrow\quad \mathscr{F}_\omega=\sum_{a=1}^d\mathscr F^a_\omega\otimes\xi^*_a\in T_1^1(M) \otimes_{\cin(M)}\X^\mathcal{V}(P)^G.$$
      
In the general case, one has the following result, see \cite[Proposition 12]{BLATP}:

\begin{Pro}\label{pro:Lorentz-strength}
    If $\pi: (P,\widehat{g})\longrightarrow (M,\overline{g})$ is a Kaluza-Klein principal $G$-bundle with $\widehat g=\Psi^{-1}(\omega,\beta,\overline g)$, then its Lorentz strength endomorphism can be written as a finite sum $$\mathscr{F}_\omega=\sum_{a=1}^k\mathscr{F}_{\omega}^a\otimes \widetilde{\boldsymbol{\xi}}_a,\quad \mathscr{F}_{\omega}^a\in T_1^1(M),\ \widetilde{\boldsymbol{\xi}}_a\in\X^\mathcal{V}(P)^G.$$ 
    Moreover, a smooth map $\widetilde{\Phi}: (N,g)\longrightarrow (P,\widehat{g})$ is horizontally harmonic if and only if the tension field of $\Phi=\pi\circ\widetilde \Phi$ is given by
     \begin{align}\label{eq:tension-field}
         \tau(\Phi)=-\sum_{a=1}^k     [\Phi^*(\mathscr{F}_\omega^a)](p_g^{-1}(\widetilde\Phi^*[p_{\widehat g}(\widetilde{\boldsymbol{\xi}}_a)]))-\pi_{*}\left(\Tr_g\big[\widetilde{\Phi}^{*}\bm{T}\big]\right).
     \end{align}      If $G$ has trivial adjoint group, then one can take $k=\dim\g$, $\widetilde{\boldsymbol{\xi}}_a=\xi_a^*$ and $\mathscr{F}^a_\omega=p_{\overline g}^{-1}\circ p_{\Omega^a_\omega}\in T^1_1(M)$. 
\end{Pro}

\section[Infinitesimal symmetries and Noether invariants]{Infinitesimal symmetries and Noether invariants for the Dirichlet variational problem}\label{sec:Infinitesimal-symmetries-Dirichlet-variational-problem}

In what follows we concentrate in obtaining the Noether invariants for the Dirichlet  functional in the framework of first order geometrical calculus variations. A straightforward computation proves the following:

\begin{Lem}[Covariance of the Dirichlet energy under diffeomorphisms]\label{pro:covariance-energy}
    Let $(N,g)$, $(M,\overline{g})$ be two Riemannian manifolds. The natural action of the group of diffeomorphisms $\text{Diff}(N)\times \text{Diff}(M)$ on the space of smooth maps 
    \begin{align*} \rho: \text{Diff}(N)\times \text{Diff}(M)\times C^{\infty}(N,M)\longrightarrow C^{\infty}(N,M)
    \end{align*}
 is defined in such a way that, given $(\sigma,\tau)\in \text{Diff}(N)\times\text{Diff}(M)$, $\Phi\in C^{\infty}(N,M)$, one has
    \begin{align*}
        \rho_{(\sigma,\tau)}(\Phi):=\tau\circ\Phi\circ\sigma^{-1},
    \end{align*}
and the Dirichlet energy functional $E_{g,\overline{g}}$ satisfies the following covariance  property with respect to it
    \begin{align*}
        E_{g,\overline{g}}(\tau\circ\Phi\circ\sigma^{-1})=E_{\sigma^{*}g,\tau^{*}\overline{g}}(\Phi);\quad \text{that is},\quad E_{g,\overline{g}}\circ\rho_{\sigma,\tau}=E_{\sigma^{*}g,\tau^{*}\overline{g}}. 
    \end{align*}  
\end{Lem}

Now let us recall that the group of isometries $O(N,g)$ of a Riemannian manifold $(N,g)$ is a Lie group whose Lie algebra $\mathfrak o(N,g)$ is formed by the complete Killing vector fields of $(N,g)$, see \cite[Chapter 9: Theorem 32, Proposition 33]{O'Neill}. Notice that  one has 

\begin{Cor}
The Lie group $O(N,g)\times O(M,\overline g)$  acts naturally on $\cin(N.M)$ by restriction of the action $\rho$ leaving invariant  the  Dirichlet energy; that is, for any $(\sigma,\tau)\in O(N,g)\times O(M,\overline g), \Phi\in\cin(N,M)$ one has \begin{align*}
        E_{g,\overline{g}}(\tau\circ\Phi\circ\sigma^{-1})=E_{g,\overline{g}}(\Phi). 
    \end{align*} \end{Cor}

Using the results of  \cite{PL, Rawnsley}  one gets immediately the following Noether theorem for harmonic maps:

\begin{thm}\label{teo:simetrias-infintesimales-e-invariantes-Noether}
	If $\Phi\colon (N,g)\longrightarrow (M,\overline g)$ is a harmonic map, for any $(\xi_N,\xi_M)\in \mathfrak \mathfrak o(N,g)\times \mathfrak o(M,\overline g)$, one has  $$d*_g\left[-\Phi^*(p_{\overline g}(\xi_M))+p_{\Phi^*\overline g}(\xi_N)- \mathcal E_{g,\overline g}(\Phi)\cdot p_g(\xi_N)\right]=0.$$ That is, the  $1$-form $-\Phi^*(p_{\overline g}(\xi_M))+p_{\Phi^*\overline g}(\xi_N)- \mathcal E_{g,\overline g}(\Phi)\cdot p_g(\xi_N)\in\Omega^{1}(N)$ has vanishing $g$-codifferential, $\delta_g\left[-\Phi^*(p_{\overline g}(\xi_M))+p_{\Phi^*\overline g}(\xi_N)- \mathcal E_{g,\overline g}(\Phi)\cdot p_g(\xi_N)\right]=0$. Equivalently $$p_g^{-1}\left[-\Phi^*(p_{\overline g}(\xi_M))+p_{\Phi^*\overline g}(\xi_N)- \mathcal E_{g,\overline g}(\Phi)\cdot p_g(\xi_N)\right]$$ is a divergence free vector field   with respect to the metric $g$.
\end{thm}

\begin{Cor}
If $N$ is one dimensional and connected,  with $\Vol_g=f\cdot dx$, then the function ${\overline g(\Phi^\sharp(\xi_M),\dot\Phi)}/{f}$ is  constant. \end{Cor}

\section[Conservation laws for Kaluza-Klein harmonic maps]{Conservation laws for Kaluza-Klein harmonic maps}

Next, we examine the conservation laws for Kaluza-Klein harmonic maps arising from Killing vector fields on the target Kaluza-Klein principal G-bundle, with the aim of exploring a potential generalization of the ``Kaluza-Klein'' miracle. As Equation (\ref{eq:tension-field}) implies, this problem is directly tied to the existence of Killing vector fields on the principal G-bundle originating from G-invariant vertical vector fields. To address this, we present a formulation of Theorem \ref{teo:simetrias-infintesimales-e-invariantes-Noether} specifically tailored to this context.
     
\begin{thm}\label{teo:simetrias-infintesimales-e-invariantes-Noether-fibrados-Kaluza-Klein} 
	Let $\pi\colon (P,\widehat g) \longrightarrow (M,\overline g)$ be a Kaluza-Klein principal bundle and $(N,g)$ an oriented Riemannian manifold. The Lie group $O(P,\widehat g)$ of isometries acts naturally on $\cin(N,P)$ leaving invariant the Dirichlet energy. Given a $G$-equivariant map $\boldsymbol{\xi}\in\cin(P,\g)^G$ if its associated $G$-invariant vertical vector field $\widetilde{\boldsymbol{\xi}}\in\X(P)$ is a $\widehat g$-Killing vector field, then one has   $\widetilde{\boldsymbol{\xi}}\in \mathfrak o(P,\widehat g)$. Moreover,   if $\widetilde\Phi\colon (N,g) \longrightarrow (P,\widetilde g)$   is a harmonic map and $*_g$ is the Hodge star operator of $(N,g)$, then it holds  $$d*_g\left[\widetilde\Phi^*(p_{\widehat g}(\widetilde{\boldsymbol{\xi}}))\right]=0.$$  That is, the  $1$-form $\widetilde \Phi^*(p_{\widehat g}(\widetilde{\boldsymbol{\xi}}))\in\Omega^{1}(N)$ has vanishing $g$-codifferential, $\delta_g\left[\widetilde\Phi^*(p_{\widehat g}(\widetilde{\boldsymbol{\xi}}))\right]=0$. Equivalently $$p_g^{-1}\left[\widetilde\Phi^*(p_{\widehat g}(\widetilde{\boldsymbol{\xi}}))\right]\in\X(N)$$ is a divergence free vector field  with respect to the metric $g$.
\end{thm}

\begin{proof}
 The Lie group $O(P,\widehat g)$ of isometries of the Kaluza-Klein metric has a natural right action $\bm{R}\colon P\times O(P,\widehat g)\to P$ and its Lie algebra $\mathfrak{o}(P,\widehat g)$ is formed by the complete $\widehat g$-Killing vector fields. Moreover, any $D\in \mathfrak{o}(P,\widehat g)$ gets identified with its associated fundamental vector field $D^*$ defined by the natural right action $\bm{R}$, see \cite[Chapter 9: Proposition 33]{O'Neill}. Now, given $\boldsymbol{\xi}\in \cin(P,\g)^G$ its associated $G$-invariant vertical vector field $\widetilde{\boldsymbol{\xi}}\in\X^\mathcal{V}(P)^G$ is always complete, since its flow is given by $\tau_t(p)=R_{\exp_{\boldsymbol{\xi}(p)}(t)}(p)$ and therefore if $\widetilde{\boldsymbol{\xi}}$ is a $\widehat g$-Killing vector field, then $\widetilde{\boldsymbol{\xi}}\in\mathfrak{o}(P,\widehat g)$. The rest of the claims follow from Theorem \ref{teo:simetrias-infintesimales-e-invariantes-Noether}.
\end{proof}

     Thanks to Theorem \ref{teo:simetrias-infintesimales-e-invariantes-Noether-fibrados-Kaluza-Klein}, in order to obtain the Noether invariants for the Dirichlet variational problem on a Kaluza-Klein principal $G$-bundle, we have to study the Lie group of isometries of the Kaluza-Klein metric or infinitesimally the Lie algebra of its Killing vector fields. The latter is the approach that we follow in this section. 
    We start recalling, see for instance \cite[Chapter VI]{GHV2}, that for any vector space $V$ the connection $\omega$ induces  an  exterior covariant differential operator $$d^\omega\colon \Omega^\bullet(P,V)\to\Omega^{\bullet+1}(P,V)$$ given by $d^\omega:=\mathcal{H}^*\circ d$, where $\mathcal H=\Id_{TP}-\omega$ is the horizontal endomorphism of $P$ defined by $\omega$. Moreover, if one has a representation $\rho\colon G\to\Aut(V)$, the exterior covariant differential $d^\omega$ leaves invariant the $\cin(M)$-submodule $\Omega^\bullet_\mathrm{Bas}(P,V)\subset \Omega^\bullet(P,V)$ of basic forms (i.e $G$-invariant and horizontal forms). Since there is a natural isomorphism of $\mathbb Z$-graded $\cin(M)$-modules $$\varphi^\bullet_\rho\colon \Omega^\bullet_\mathrm{Bas}(P,V)\xrightarrow{\sim}\Omega^\bullet(M,P\times_\rho V),$$ with $\pi_\rho\colon P\times_\rho V\to M$ the associated vector bundle, it follows that $\omega$ induces a connection $\nabla^\rho$ on $P\times_\rho V$ such that its exterior covariant differential $d^{\nabla^\rho}$ makes commutative the following diagram 
\[\begin{tikzcd}
	\Omega^\bullet_\mathrm{Bas}(P,V) && \Omega^{\bullet+1}_\mathrm{Bas}(P,V) \\
	\\
	\Omega^\bullet(M,P\times_\rho V) && \Omega^{\bullet+1}(M,P\times_\rho V)
	\arrow["d^\omega", from=1-1, to=1-3]
	\arrow["\varphi^\bullet_\rho"', "\wr", from=1-1, to=3-1]
	\arrow["\varphi^\bullet_\rho", "\wr
	"', from=1-3, to=3-3]
	\arrow["d^{\nabla^\rho}", from=3-1, to=3-3]
\end{tikzcd}\] In particular, one has $$\nabla^\rho_D s= \varphi^0_\rho(i_{D^h}d^\omega ((\varphi^0_\rho)^{-1}(s))),\quad\quad D\in\X(M),s\in\Gamma(M,P\times_\rho V).$$

\begin{thm}\label{teo:Killing-vector-fields}
	If $\pi:(P,\widehat g)\longrightarrow (M,\overline g)$ is a Kaluza-Klein principal $G$-bundle with $\widehat g=\Psi^{-1}(\omega,\beta,\overline g)$, then it holds:
\begin{enumerate}
\item For every $\xi\in\mathfrak g$, the fundamental vector field $\xi^*\in\X(P)$ is a complete $\widehat g$-Killing vector field.\item Given $\boldsymbol{\nu}\in C^\infty(P,\mathfrak{g})^G$, its associated $G$-invariant vertical vector field $\widetilde{\boldsymbol{\nu}}\in\X^\mathcal{V}(P)^G$ is a $\widehat g$-Killing vector field if and only if
\begin{enumerate}
\item For every $p\in P$, the metric $\beta_p$ is $\mathrm{ad}_{\nu(p)}$-invariant (i.e $\mathrm{ad}_{\boldsymbol{\nu}(p)}$ is $\beta_p$-skew-symmetric); that is $$\beta_p([\boldsymbol{\nu}(p),\xi_1],\xi_2)+\beta_p(\xi_1,[\boldsymbol{\nu}(p),\xi_2])=0,\quad\quad \xi_1,\xi_2\in\mathfrak{g}.$$
\item $\boldsymbol{\nu}$ is $\omega$-covariantly constant; that is $$d^\omega\boldsymbol{\nu}=0.$$ Equivalently, $\boldsymbol{\nu}$ thought as a section of the adjoint bundle $\boldsymbol\nu\in\Gamma(M,\ad P)$ is $\nabla^\ad$-covariantly constant; that is $\nabla^\ad\boldsymbol{\nu}=0$.
\end{enumerate}
\end{enumerate}
\end{thm}

\begin{proof}
1. The global flow of $\xi^*$ is $\tau_t=R_{\exp_\xi(t)}$. Since $\widehat g$ is $G$-invariant, we	have $\tau_t^*\widehat g=\widehat g$ and therefore the Lie derivative $L_{\xi^*}\widehat g=0$ vanishes.

2. We have to study under what conditions $L_{\widetilde{\boldsymbol{\nu}}}\widehat g=0$. Since we have a direct sum decomposition $\X(P)=\X^\mathcal{V}(P)\oplus\X^H(P)$, bearing in mind the isomorphisms $\X^\mathcal{V}(P)\simeq\cin(P)\otimes_\R\mathfrak{g}$, $\X^\mathcal H(P)=\cin(P)\otimes_{\cin(M)}\X_B(P)$, where $\X_B(P)$ is the $\cin(M)$-module of basic vector fields on $P$, it follows that $L_{\widetilde{\boldsymbol{\nu}}}\widehat g=0$ if and only if \begin{align*}
	&(a)\quad  (L_{\widetilde{\boldsymbol{\nu}}}\widehat g)(\xi_1^*,\xi_2^*)=0,\quad\quad \xi_1,\xi_2\in\mathfrak{g},\\
	&(b)\quad  (L_{\widetilde{\boldsymbol{\nu}}}\widehat g)(B_1,B_2)=0, \quad\quad B_1,B_2\in\X_B(P),\\
	&(c)\quad (L_{\widetilde{\boldsymbol{\nu}}}\widehat g)(\xi^*,B)=0,  \quad\quad \xi\in\mathfrak{g},B_\in\X_B(P).
\end{align*}
(a) One has $$L_{\widetilde{\boldsymbol{\nu}}}\widehat g(\xi_1^*,\xi_2^*)=\widetilde{\boldsymbol{\nu}}[\widehat g(\xi_1^*,\xi_2^*)]-\widehat g([\widetilde{\boldsymbol{\nu}},\xi_1^*],\xi_2^*)-\widehat g(\xi_1^*,[\widetilde{\boldsymbol{\nu}},\xi_2^*])=\widetilde{\boldsymbol{\nu}}[\widehat g(\xi_1^*,\xi_2^*)]$$ where we have used the fact that for every $\xi\in\mathfrak{g}$ one has $[\xi^*,\widetilde{\boldsymbol{\nu}}]=0$, because $\widetilde{\boldsymbol{\nu}}$ is $G$-invariant and the global flow of $\xi^*$ is $\tau_t=R_{\exp_\xi(t)}$. On the other hand, for every $p\in P$ we have $$[\widehat g(\xi_1^*,\xi_2^*)](p)=\widehat g_p((\xi_1^*)_p,(\xi_2^*)_p)=\beta_p(\xi_1,\xi_2).$$ Hence \begin{align*}
 \{\widetilde{\boldsymbol{\nu}}[\widehat g(\xi_1^*,\xi_2^*)]\}(p)&=\widetilde{\boldsymbol{\nu}}_p[\widehat g(\xi_1^*,\xi_2^*)]=[{\boldsymbol{\nu}(p)}]^*_p[\widehat g(\xi_1^*,\xi_2^*)]=\left.\frac{d\ }{dt}\right|_{t=0}[\widehat g(\xi_1^*,\xi_2^*)]\}(p\cdot\exp_{\boldsymbol{\nu}(p)}(t))=\\&=\left.\frac{d\ }{dt}\right|_{t=0}\beta_{p\cdot\exp_{\boldsymbol{\nu}(p)}(t)}(\xi_1,\xi_2)= \left.\frac{d\ }{dt}\right|_{t=0}\beta_{p}(\Ad_{\exp_{\boldsymbol{\nu}(p)}(t)}(\xi_1),\Ad_{\exp_{\boldsymbol{\nu}(p)}(t)}(\xi_2))=\\&=
 \beta_{p}\left(\left.\frac{d\ }{dt}\right|_{t=0}\Ad_{\exp_{\boldsymbol{\nu}(p)}(t)}(\xi_1),\xi_2\right)+ \beta_{p}\left(\xi_1, \left.\frac{d\ }{dt}\right|_{t=0}\Ad_{\exp_{\boldsymbol{\nu}(p)}(t)}(\xi_2)\right)=\\&=\beta_p(\mathrm{ad}_{\boldsymbol{\nu}(p)}(\xi_1),\xi_2)+\beta_p(\xi_1,\mathrm{ad}_{\boldsymbol{\nu}(p)}(\xi_2))=\beta_p([\boldsymbol{\nu}(p),\xi_1],\xi_2)+\beta_p(\xi_1,[\boldsymbol{\nu}(p),\xi_2]). 
 \end{align*}This is condition 2.(a) of the statement.
 
 (b) If $B_1=D_1^h$, $B_2=D_2^h$, with $D_1,D_2\in\X(M)$, then we get $$\quad  L_{\widetilde{\boldsymbol{\nu}}}\widehat g(B_1,B_2)=\widetilde{\boldsymbol{\nu}}[\widehat g(B_1,B_2)]-\widehat g([\widetilde{\boldsymbol{\nu}},B_1],B_2)+\widehat g(B_1,[\widetilde{\boldsymbol{\nu}},B_2])=0.$$ Because, on the one hand $$\widetilde{\boldsymbol{\nu}}[\widehat g(B_1,B_2)]=\widetilde{\boldsymbol{\nu}}[\pi^*\overline g(D_1^h,D_2^h)]=\widetilde{\boldsymbol{\nu}}[\pi^*[\overline g (D_1,D_2)]]=0$$since $\widetilde{\boldsymbol{\nu}}$ is a vertical vector field; whereas on the other, $[\widetilde{\boldsymbol{\nu}},B_1]$ is a vertical vector field since $\widetilde{\boldsymbol{\nu}}\underset{\pi}{\sim}0$ and $B_1\underset{\pi}{\sim} D_1$. Hence $\widehat g([\widetilde{\boldsymbol{\nu}},B_1],B_2)=0$, since $\mathcal{V}P$ is $\widehat g$-orthogonal to $\mathcal{H}P$. The same argument shows that $\widehat g(B_1,[\widetilde{\boldsymbol{\nu}},B_2])=0$.
 
 (c) It holds $$L_{\widetilde{\boldsymbol{\nu}}}\widehat g(\xi^*,B)={\widetilde{\boldsymbol{\nu}}}[\widehat g(\xi^*,B)]- \widehat g([{\widetilde{\boldsymbol{\nu}}},\xi^*],B)- \widehat g(\xi^*,[{\widetilde{\boldsymbol{\nu}}},B])=\widehat g(\xi^*,[B,{\widetilde{\boldsymbol{\nu}}}])$$ because $\widehat g(\xi^*,B)=0$ since $\mathcal{V}P$ is $\widehat g$-orthogonal to $\mathcal{H}P$ and $\widehat g([{\widetilde{\boldsymbol{\nu}}},\xi^*],B)=0$ since we have already seen above in (a) that $[\xi^*,\widetilde{\boldsymbol{\nu}}]=0$. Therefore, $L_{\widetilde{\boldsymbol{\nu}}}\widehat g(\xi^*,B)=0$ for any $\xi^*, B$  if and only if $\widehat g(\xi^*,[B,{\widetilde{\boldsymbol{\nu}}}])=0$ for any $\xi^*, B$. Since $\xi^*$ is arbitrary, $[B,{\widetilde{\boldsymbol{\nu}}}]$ is a vertical vector field and the restriction of $\widehat g$ to $VP$ is non-degenerated it follows that $L_{\widetilde{\boldsymbol{\nu}}}\widehat g(\xi^*,B)=0$ for any $\xi^*, B$ if and only if $[B,{\widetilde{\boldsymbol{\nu}}}]=0$ for any $B$. If $\mathfrak{B}=\{\xi_1,\ldots,\xi_d\}$ is a basis of the Lie algebra $\mathfrak g$, then we have $$\boldsymbol{\nu}=\sum_{a=1}^d \boldsymbol{\nu}^a\xi_a,\quad\quad \boldsymbol{\nu}^a\in\cin(P),$$ whence $$\widetilde{\boldsymbol{\nu}}=\sum_{a=1}^d \boldsymbol{\nu}^a\xi_a^*.$$ Thus $$[B,\widetilde{\boldsymbol{\nu}}]=\left[B, \sum_{a=1}^d \boldsymbol{\nu}^a\xi_a^*\right]=\sum_{a=1}^d B(\boldsymbol{\nu}^a)\xi_a^*+\sum_{a=1}^d\boldsymbol{\nu}^a[B,\xi_a^*]=\left[\sum_{a=1}^d B(\boldsymbol{\nu}^a)\xi_a\right]^*=[B(\boldsymbol{\nu})]^*=[d\boldsymbol{\nu}(B)]^*.$$ Where we have used the fact that $[B,\xi_a^*]=0$. This is so because on the one hand $[B,\xi_a^*]$ is a vertical vector field by the reasoning used in part (b) above. Whereas on the other, $[B,\xi_a^*]$ is a horizontal vector field since  the Lie bracket of a horizontal vector field and a fundamental vector field is always a horizontal vector field, see \cite[Lemma p. 78]{kobayashi1963foundations}. Therefore, we have $$[B,\widetilde{\boldsymbol{\nu}}]=0,\quad \forall\ B\in\X_B(P)$$ if and only if $$d{\boldsymbol{\nu}}(B)=0,\quad \forall\ B\in\X_B(P).$$ Since $\X^\mathcal{H}(P)=\cin(P)\otimes_{\cin(M)}\X_B(P)$, it follows that the previous conditions are equivalent to  $$d{\boldsymbol{\nu}}(H)=0,\quad \forall\ H\in\X^\mathcal H(P)\Longleftrightarrow d^\omega \boldsymbol{\nu}=0$$ finishing thus the proof.
\end{proof}

\begin{De}
	Let $\pi:(P,\widehat g)\longrightarrow (M,\overline g)$ be a Kaluza-Klein principal $G$-bundle. We will denote by:
	\begin{enumerate}
		\item $H^0(M,\ad P)^{\nabla^\ad}$ the space of global sections of the adjoint bundle that are $\nabla^\ad$-covariantly constant.
		\item $\mathfrak{R}(P,\widehat g)$ the Lie subalgebra of the Lie algebra $\cin(P,\mathfrak{g})^G$ formed by those elements whose associated $G$-invariant vertical vector field is a $\widehat g$-Killing  vector field; that is, $$\mathfrak{R}(P,\widehat g)=\{\boldsymbol{\xi}\in \cin(P,\mathfrak{g})^G\colon L_{\widetilde{\boldsymbol{\xi}}}\widehat g=0\}.$$
	\end{enumerate}  \end{De}
	
\section{Adjoint infinitesimal  symmetries for Kaluza-Klein harmonic maps} If $\pi:(P,\widehat g)\longrightarrow (M,\overline g)$ is a Kaluza-Klein principal $G$-bundle, then it follows from Theorem \ref{teo:Killing-vector-fields} that there are natural Lie algebra inclusions $$\mathbf{f}\colon \mathfrak g\hookrightarrow \mathfrak o(P,\widehat g),\quad\quad \mathbf{a}\colon \mathfrak{R}(P,\widehat g)\hookrightarrow  \mathfrak o(P,\widehat g)$$ such that $\mathbf{f}$ sends $\xi\in\mathfrak g$ to its associated fundamental vector field $\mathbf{f}(\xi)=\xi^*\in\X(P)$ and    $\mathbf{a}$ maps an element  $\boldsymbol{\xi}\in \mathfrak{R}(P,\widehat g)$ to its associated vertical $G$-invariant vector field $\mathbf{a}(\boldsymbol{\xi})=\widetilde{\boldsymbol\xi}\in\X(P)$. It is important to remark that unless the adjoint group $\Ad(G)$ is trivial, the images of these Lie algebra maps do not coincide in general, $\Ima\mathbf{f}\neq\Ima\mathbf{a}$. Moreover, one  easily checks that  $$\Ima\,\mathbf{f}\cap\Ima\,\mathbf{a}\simeq \mathfrak g^G$$ where $\mathfrak g^G$ is the Lie subalgebra of $\g$ invariant under the adjoint action of $G$, which coincides with the Lie algebra of the center $Z(G)$ of the lie group $G$, and is contained in the center of the Lie algebra, $\mathfrak g^G\hookrightarrow Z(\mathfrak g)$. Since $G\subset O(P,\widehat g)$ is the natural isometry subgroup of the Kaluza-Klein principal $G$-bundle, we say that the elements of the Lie subalgebra   $\Ima\,\mathbf{f}\subset \mathfrak o(P,\widehat g)$ are the {obvious} infinitesimal symmetries for the Dirichlet variational problem. On the other hand we have  the following:
\begin{De}
We refer to the elements of the Lie algebra $\mathfrak{R}(P,\widehat g)$, or those of the Lie subalgebra $\Ima\,\mathbf{a}$, as the adjoint infinitesimal symmetries of  $(P,\widehat g)$. Furthermore, the elements of the Lie subalgebra $\Ima\, \mathbf{a}$ that do not belong to $\Ima\, \mathbf{f}$ are called the exceptional (or hidden) infinitesimal symmetries for the Dirichlet variational problem.
\end{De}

\begin{Rem}
The terminology for the adjoint symmetries is justified because they are naturally identified with sections of the adjoint vector bundle $\ad P\to M$.
\end{Rem}

	The following is well known, see, for instance, \cite[Propositions 2.3.7, 2.5.2]{Joyce}.
	\begin{Pro}\label{pro:dimension-covariantemente-constantes}
		Let $\pi:P\longrightarrow M$ be a principal $G$-bundle endowed with a principal connection $\omega$ and assume that $M$ is connected. It holds:
		\begin{enumerate}
		\item The holonomy groups $\mathrm{Hol}(P,\omega)\subset G$, $\mathrm{Hol}(\ad P,\nabla^\ad)\subset\Aut(\mathfrak{g})$ of the principal $G$-bundle and   of its adjoint bundle, respectively, are related as follows: $$\mathrm{Hol}(\ad P,\nabla^\ad)=\Ad(\mathrm{Hol}(P,\omega))$$ where $\Ad\colon G\to\Aut(\mathfrak{g})$ is the adjoint representation.
		\item The space of $\nabla^\ad$-covariantly constant global sections of the adjoint bundle $\ad P$ gets identified with $$H^0(M,\ad P)^{\nabla^\ad}=\mathfrak{g}^{\mathrm{Hol}(\ad P,\nabla^\ad)}$$ the invariant vector subspace  under the holonomy representation and therefore it is a finite dimensional real vector space such that $\dim H^0(M,\ad P)^{\nabla^\ad}\leq \dim\mathfrak{g}$. 
		\end{enumerate}
	\end{Pro}
	
	Thanks to Theorem \ref{teo:Killing-vector-fields} one has $\mathfrak{R}(P,\widehat g)\subset H^0(M,\ad P)^{\nabla^\ad}$, whence we get the following result.
	\begin{Cor}\label{cor:dimesion-bound-G-invariant-vertical-Killing-vector-fields}
		Let $\pi:(P,\widehat g)\longrightarrow (M,\overline g)$ be a Kaluza-Klein principal $G$-bundle with $\widehat g=\Psi^{-1}(\omega,\beta,\overline g)$ and $M$ connected. The Lie algebra $\mathfrak{R}(P,\widehat g)$ of $G$-invariant vertical $\widehat g$-Killing vector fields is a finite dimensional real vector space such that $$\dim \mathfrak{R}(P,\widehat g)\leq \dim H^0(M,\ad P)^{\nabla^\ad}\leq \dim\mathfrak{g}.$$ 	\end{Cor}
		
		\begin{De} Let $\pi:(P,\widehat g)\longrightarrow (M,\overline g)$ be a Kaluza-Klein principal $G$-bundle.
	A Kaluza-Klein metric $\widehat g$ is called  \textbf{maximally adjoint-symmetric} if $\dim  \mathfrak{R}(P,\widehat g)=\dim\mathfrak g$. In this case we say that $(P,\widehat g)$ is   maximally adjoint-symmetric.
	\end{De}
	
\begin{Rem}\label{obs:maximally-adjoint-symmetric}
Notice that  $(P,\widehat g)$ is a maximally adjoint-symmetric Kaluza-Klein principal $G$-bundle if and only if one has  an equality $\mathfrak{R}(P,\widehat g)= H^0(M,\ad P)^{\nabla^\ad}$ of vector spaces of dimension $\dim\mathfrak g$.
\end{Rem}

In the classical case of a $U(1)$-principal bundle $(P,\widehat g)$ considered by Kaluza and Klein, the metric $\widehat g$ is maximally adjoint-symmetric and this fact leads to the so-called ``Kaluza-Klein miracle''. Therefore in what follows we will restrict ourselves to study the case of Kaluza-Klein metrics  that are maximally adjoint-symmetric.

\section{	maximally adjoint-symmetric Kaluza-Klein metrics}

As we have seen in Theorem \ref{teo:metricas-fibrado-adjunto}, there is a natural $\Aut(P)$-equivariant isomorphism
\begin{eqnarray*}
\Psi:\mathrm{Met}_{KK}(P) &\overset{\sim}{\longrightarrow} & \mathcal{A}(P)\times C^\infty(P,\mathrm{Met}(\mathfrak g))^G\times \mathrm{Met}(M)\\ 
\widehat{g}\quad &\longmapsto & \quad (\omega,\quad \quad\quad\quad  \quad\beta,\quad \quad \quad\quad\quad \overline{g}). \end{eqnarray*} Therefore,  bearing in mind part 2 of Theorem \ref{teo:simetrias-infintesimales-e-invariantes-Noether-fibrados-Kaluza-Klein},  in order to determine if a Kaluza-Klein metric $\widehat g=\Psi^{-1}(\omega,\beta, \overline g)$ on $P$ is maximally adjoint-symmetric  there are two sets of conditions that we need to analyze: one for $\omega$, Theorem \ref{teo:simetrias-infintesimales-e-invariantes-Noether-fibrados-Kaluza-Klein} case 2 (b) and another for $\beta$, Theorem \ref{teo:simetrias-infintesimales-e-invariantes-Noether-fibrados-Kaluza-Klein} case 2 (a).
	
	\subsection{Conditions on $\omega$}
	Now we proceed to analyze what conditions has to satisfy a principal $G$-connection in order that the adjoint bundle admits the maximal possible number of covariantly constant sections.

	\begin{thm}\label{teo:connections-central-holonomy} Let $\pi:P\longrightarrow M$ be a principal $G$-bundle endowed with a principal connection $\omega$ and assume that $M$ is connected.
One has the equality $$\dim H^0(M,\ad P)^{\nabla^\ad}=\dim\mathfrak{g}$$ if and only if  $(\ad P,\nabla^{\ad})$ has trivial holonomy and hence  it is a parallelizable flat vector bundle. This condition is equivalent to saying that $\omega$ has holonomy contained in the kernel of the adjoint representation $\Ad\colon G\to\Aut(\g)$ and therefore it implies that  $\omega$ is a central connection, i.e $\widehat\Omega^\omega\in\Omega^2(P,Z(\mathfrak{g}))$.
\end{thm}

\begin{proof}
	 Thanks to part 2 of Proposition \ref{pro:dimension-covariantemente-constantes}, it holds $\dim H^0(M,\ad P)^{\nabla^\ad}=\dim\mathfrak{g}$ if and only if the holonomy group $\mathrm{Hol}(\ad P,\nabla^\ad)$ acts trivially on $\mathfrak{g}$ and by part 1 of the same proposition this is the case if and only if $\Ad(\mathrm{Hol}(P,\omega))=\Id_{\g}\Longleftrightarrow\mathrm{Hol}(P,\omega)\subset \Ker(\Ad\colon G\to\Aut\mathfrak g) $. Therefore, choosing a base point $x\in M$, the parallel translation of a basis $\{\xi_a\}_{a=1}^d$ of $(\ad P)_x\simeq \g$  produces a $\nabla^\ad$-flat frame $\{{\boldsymbol{\xi}}_a\}_{a=1}^d$ for $\ad P$, whence $(\ad P,\nabla^\ad)$ is a flat vector bundle endowed with a parallel trivialization. 	 Since $\nabla^\ad$  has curvature $0=R^{\nabla^{\ad}}\in\Omega^2(M,\End(\ad P))$ induced by the $2$-form $\ad(\widehat \Omega^\omega)\in\Omega^2(P,\End\mathfrak g)$, it follows that  $\ad(\widehat \Omega^\omega)=0$ and we conclude that $\widehat \Omega^\omega$ takes values in $\Ker(\ad\colon\g\to\End(\g))=Z(\g).$  
	\end{proof}
	
	It is well known that there is an identification $\Ker(\Ad\colon G\to\Aut(\g))=C_G(G^{\circ})$ of the kernel of the adjoint representation with the centralizer of the connected component of the identity of $G$ and thus $\Ad(G)\simeq G/C_G(G^{\circ})$. 
	
	Therefore, according to Theorem \ref{teo:connections-central-holonomy},  in order to determine the Kaluza-Klein metrics on a principal $G$-bundle $P$ with maximal dimension of vertical $G$-invariant Killing vector fields we need to parametrize the subspace  of $\mathcal A(P)$ formed by central connections on $P$ whose holonomy is contained in $\Ker(\Ad)$. 

With respect to the space   of central connections one has the following result.

	\begin{thm}\label{teo:central-connections}
The space $\mathcal A_\mathfrak{z}(P)$ of central connections on a principal $G$-bundle $\pi:P\longrightarrow M$ admits an affine parametrization $$\phi\colon \Omega^1(M,Z(\ad P))\times \mathcal A_\mathrm{flat}(P_{\Ad}) \xrightarrow{\sim}  \mathcal A_\mathfrak{z}(P),$$ where $Z(\ad P)=P\times_{\Ad}Z(\g)$ is the central adjoint bundle of $P$ and $\mathcal A_\mathrm{flat}(P_{\Ad})$ is the space of flat connections on the principal adjoint bundle $P_{\Ad}$ associated  to P, which is the principal $\Ad(G)$-bundle   defined by $P_{\Ad}=P/C_G(G^{\circ})\to M$.\end{thm}
	
	\begin{proof} 
		 
 Taking into account that the association functor is exact it follows that the natural exact sequence of Lie algebras $0\to Z(\g)\to\g\xrightarrow{\pi_{\g}}\g/Z(\g)\to 0$ induces an exact sequence of vector bundles $$0\to  Z(\ad P )\to  \ad P\xrightarrow{\pi_\g}  \ad(P_{Ad})\to 0$$  where we have used  the well known property $\mathrm{Lie}(\Ad(G))=\mathfrak g/Z(\mathfrak g)$ that leads to the identification $P\times_{\Ad}\left(\mathfrak g/Z(\mathfrak g)\right)\simeq P_{\Ad}\times_{\Ad}\mathrm{Lie}(\Ad(G))=\ad(P_{\Ad})$. The latter exact sequence splits by means of a vector bundle morphism $\sigma\colon  \ad(P_{Ad})\to  \ad P$ such that $\pi_\mathfrak{g}\circ\sigma=\Id_{\ad(P_{\Ad})}$.  Thus the exact sequence  $$0\to T^*M\otimes Z(\ad P )\to T^*M\otimes \ad P\xrightarrow{\pi_\g} T^*M\otimes \ad(P_{Ad})\to 0$$ also splits via $\boldsymbol{\sigma}=\Id_{T^*M}\otimes\sigma$. Taking into account that $\mathcal A(P)$, $\mathcal A(P_{\Ad})$ are affine spaces modeled, respectively, on the $\cin(M)$-modules $\Omega^1(M,\ad P)$, $\Omega^1(M,\ad(P_{\Ad}))$, it follows that the quotient morphism of principal bundles $q\colon P\to P_{\Ad}$ induces a natural surjective affine map  $$\mathcal A(P)\xrightarrow{\pi_\g}\mathcal A (P_{\Ad})$$whose fibers are affine spaces modeled on the $\cin(M)$-module $\Omega^1(M,Z(\ad P))$. A connection $\omega\in\mathcal A(P)$ is central if and only if $\pi_\mathfrak{g}(\omega)\in\mathcal A(P_{\Ad})$ is a flat connection and thus we get a map $$\mathcal A_\mathfrak{z}(P)\xrightarrow{\pi_g}\mathcal A_\mathrm{flat}(P_{\Ad}).$$ It follows from the previous results that after choosing a reference central connection $\omega_c\in\mathcal A_\mathfrak{z}(P)$, we obtain a map $\tilde\sigma\colon \mathcal A_{\mathrm{flat}}(P_{\Ad})\to \mathcal A_\mathfrak{z}(P)$, defined  by $\tilde\sigma(\overline\omega)=\omega_c+\boldsymbol{\sigma}(\overline\omega-\pi_\mathfrak{g}(\omega_c))$, that is a section of $\pi_\mathfrak{g}\colon \mathcal A_\mathrm{flat}(P_{\Ad})\to\mathcal A_\mathfrak{z}(P)$ that
 provides the identification $$\phi\colon  \Omega^1(M,Z(\ad P))\times \mathcal A_\mathrm{flat}(P_{\Ad})\xrightarrow{\sim} \mathcal A_\mathfrak{z}(P)$$  defined by $\phi(\eta,\overline\omega)=\tilde\sigma(\overline\omega)+\eta$.  One easily checks that  $\phi$ is independent on the chosen reference central connection $\omega_c$. The inverse bijection $\phi^{-1}\colon \mathcal A_\mathfrak{z}(P)\xrightarrow{\sim} \Omega^1(M,Z(\ad P))\times \mathcal A_\mathrm{flat}(P_{\Ad})$ is given by $\phi^{-1}(\omega)=(\omega-\tilde\sigma(\pi_\mathfrak{g}(\omega)),\pi_\mathfrak{g}(\omega))$.
\end{proof}

\begin{Rem} Each splitting of the exact sequence of vector bundles 
 $0\to  Z(\ad P )\to  \ad P\xrightarrow{\pi_\g}  \ad(P_{Ad})\to 0$ corresponds to one of the affine parametrizations provided in Theorem \ref{teo:central-connections}.\end{Rem}

 In particular, Theorem \ref{teo:central-connections} immediately implies the following:
 
\begin{Cor}
A principal $G$-bundle $P$ admits a central connection if and only if  $P_{\Ad}$ is flat.
\end{Cor}

To determine the maximally adjoint-symmetric Kaluza-Klein metrics, we must first understand the structure of the space of flat connections on the adjoint bundle. In this respect it is well known that 
flat principal $\Ad(G)$-bundles  are classified by their holonomy representations $\rho\in\Hom_\mathrm{gr}(\pi_1(M,x), \Ad(G))$ and conversely to any such $\rho$ one associates the flat principal $G$-bundle $Q_\rho:=\widetilde M\times_{\pi_1(M,x)}\Ad(G)\to M$, where $\widetilde M$ is the universal covering space of $M$, endowed with a canonical flat connection $\omega_\rho$ and its space of flat connections gets identified with the space of solutions to the $\omega_\rho$-Maurer-Cartan equation $$\mathcal A_\mathrm{flat}(Q_\rho)=\left\{\omega_\rho+\eta\colon  \eta\in \Omega^1(M,\ad Q_\rho), d^{\omega_\rho}\eta+\frac{1}{2}\eta\underset{\ad}{\wedge}\eta=0\right\}.$$

On the other hand, to determine the Kaluza-Klein metrics of interest, Theorem \ref{teo:connections-central-holonomy} dictates that we must parametrize the subset $\mathcal A_H(P)\subset\mathcal A_\mathfrak{z}(P)$ of central connections whose holonomy is contained in $H=C_G(G^\circ)$. It follows immediately from  \cite[Chapter II, Proposition 6.1 (c)]{kobayashi1963foundations} that a central connection $\omega$  on $P$ projects under the map $\pi_\frak{g}\colon \mathcal A_\mathfrak{z}(P)\xrightarrow{\pi_g}\mathcal A_\mathrm{flat}(P_{\Ad})$ onto the subspace   $\mathcal A_0(P_{\Ad})\subset\mathcal A_\mathrm{flat}(P_{\Ad})$ of flat connections whose holonomy is trivial if and only if $\omega\in\mathcal A_H(P)$. Therefore,  considering a reference central connection $\omega_c\in\mathcal A_H(P)$ and proceeding as in Theorem \ref{teo:central-connections}, we get:

\begin{thm}\label{teo:parametrizacion-conexiones-centrales-holonomia-H}
The space $\mathcal A_H(P)$  of central connections  on a principal $G$-bundle $\pi:P\longrightarrow M$ whose 
holomomy is contained in $H$  admits a parametrization  $$\phi_H\colon  \Omega^1(M,Z(\ad P))\times \mathcal A_0(P_{\Ad})\xrightarrow{\sim} \mathcal A_H(P).$$
\end{thm}

Thus, one has that $\mathcal A_H(P)\neq\emptyset$ if and only if $ \mathcal A_0(P_{\Ad})\neq \emptyset$ and  we have the following key result:

\begin{thm}\label{teo:caracerizattion-connections-with-maximal-covarantly-constant-sections}
Let $\pi\colon P\to M$ be a principal $G$-bundle over a  connected manifold and let $H=C_G(G^{\circ})$. The following  are equivalent:
\begin{enumerate}
\item  $P$ admits a connection $\omega$ such that $\dim H^0(M,\ad P)^{\nabla^\ad}=\dim\mathfrak{g}$.
\item  $P$ admits a connection $\omega\in \mathcal A_H(P)$ with holonomy contained in $H$.
\item  $P_{\Ad}$ admits a flat connection $\overline\omega\in \mathcal A_0(P_{\Ad})$ with trivial holonomy.
\item  $P_{\Ad}$ is a trivializable principal $\Ad(G)$-bundle.
\item  $P$ admits a  reduction to $H$.
\end{enumerate}
\end{thm}

\begin{proof} We have seen in the proof of Theorem \ref{teo:connections-central-holonomy} that $\dim H^0(M,\ad P)^{\nabla^\ad}=\dim\mathfrak{g}$ if and only if $\Ad(\mathrm{Hol}(P,\omega))=\Id_{\g}\Longleftrightarrow\mathrm{Hol}(P,\omega)\subset H=\Ker(\Ad\colon G\to\Aut\mathfrak g)$. This shows that $1\Longleftrightarrow 2.$

 By the Holonomy Reduction Theorem \cite[Chapter II, Theorem 7.1]{kobayashi1963foundations} it follows that $2$ implies $5.$ On the other hand,  if $P$ admits a reduction $j\colon P'\hookrightarrow P$ to $H$, then any connection $\omega'\in\mathcal A(P')$ on the principal $H$-bundle $P'$, which always exists since $M$ is paracompact, induces by \cite[Chapter II, Proposition 6.1 (c)]{kobayashi1963foundations} a connection $\omega=j\cdot\omega'\in \mathcal A_H(P)$. Hence we have $2\Longleftrightarrow 5.$
 
    Since $H$ is a closed normal Lie subgroup of $G$, $P_{\Ad}=P/H$ is a principal $\Ad(G)$-bundle. By \cite[Chapter I, Proposition 5.6]{kobayashi1963foundations} we know that $P$ admits a reduction to $H$ if and only if $P/H\to  M$ has a section and this holds if and only if $P_{\Ad}\to M$ is a trivial principal bundle, thus $5\Longleftrightarrow 4.$
    
    Finally, if $P_{\Ad}$ admits a flat connection with trivial holonomy, then the  Holonomy Reduction Theorem \cite[Chapter II, Theorem 7.1]{kobayashi1963foundations} implies that $P_{\Ad}$ is a trivializable principal $\Ad(G)$-bundle. It is well known that the canonical flat connection of a trivial principal bundle has trivial holonomy. Hence, we have seen that $4\Longleftrightarrow 3$ and the proof is finished.
\end{proof}

\begin{Cor} If $G$ is a connected Lie group, then a principal $G$-bundle $P$ admits a connection $\omega\in \mathcal A_H(P)$ if and only if it admits a reduction to the center $Z(G)$.
\end{Cor}

\begin{Cor}\label{cor:trivial-adjoint-group-maximally-covariantly-constant-sections-adjoint-bundle} If $G$ is a Lie group with trivial adjoint group, $\Ad(G)=\Id_\g$, then  any  connection $\omega$ on  a principal $G$-bundle Let $\pi\colon P\to M$ over a  connected manifold satisfies $\dim H^0(M,\ad P)^{\nabla^\ad}=\dim\mathfrak{g}$.
\end{Cor}

In the general situation  $\mathcal A_0(P_{\Ad})$ is non empty if and only if the space of smooth sections $\Gamma(M,P_{\Ad})$ is non empty. Furthermore, one has:

\begin{Pro} \label{pro:parametrizacion-conexiones-holonomia-trivial}
	If $M$ is connected, then there is a natural bijection $\phi_{0}\colon \mathcal A_0(P_{\Ad})\xrightarrow{\sim}\Gamma(M,P_{\Ad})/\Ad(G)$ that maps a connection $\overline\omega_0\in\mathcal A_0(P_{\Ad})$ to the class defined by its $\overline\omega_0$-horizontal sections. The inverse mapping sends a class $\mathbf{s}\in\Gamma(M,P_{\Ad})/\Ad(G)$ to the natural flat connection defined by the left invariant Maurer-Cartan form of $\Ad(G)$ through the trivialization of $P_{\Ad}$ provided by any $s_0\in\mathbf{s}$.
\end{Pro}
\begin{proof}
	Given $\overline\omega_0\in\mathcal A_0(P_{\Ad})$ and a point $p_0\in (P_{\Ad})$, let $x_0\in M$ be its projection. Since the holonomy is trivial, $\mathrm{Hol}(P_{\Ad},\overline\omega_0)=\{e\}$, we can define a smooth $\overline\omega_0$-horizontal  section $s_0\colon M\to P$ by $s_0(x)=\Pi_{x_0,x}(p_0)$, where $\Pi_{x_0,x}$ denotes the $\overline\omega_0$-parallel transport on $P_{\Ad}$, by means of any path on $M$ that starts at $x_0$ and ends at $x$. If we change the reference point $p_0$ to $p_0\cdot q_H(g)$, where $q_H\colon G\to\Ad(G)=G/C_G(G^{\circ})$ is the natural quotient map, since parallel transport on $P_{\Ad}$ is $\Ad(G)$-equivariant we get a new $\overline\omega_0$-horizontal section $s_0\cdot q_H(g)\in\Gamma(M,P_{\Ad})$ such that  $(s_0\cdot q_H(g))(x)=s_0(x)\cdot q_H(g)$. We define $\phi_0(\overline\omega_0)$ as the class $[s_0]\in\Gamma(M,P_{\Ad})/\Ad(G)$ defined by the section $s_0$. 
	
	Conversely, a section $s_0\in \Gamma(M,P_{\Ad})$ induces a trivialization of $P_{\Ad}$, that is an $\Ad(G)$-equivariant diffeomorphism $\varphi_{s_0}\colon P_{\Ad}\xrightarrow{\sim} M\times \Ad(G)$. If $\theta\in\Omega^1(\Ad(G),\mathrm{Lie}(\Ad(G)))$ is the left-invariant Maurer-Cartan form of $\Ad(G)$ and $\pi_2\colon M\times\Ad(G)\to \Ad(G)$ is the natural projection, then $\overline\omega_0=\varphi_{s_0}^*(\pi_2^*\theta)\in\Omega^1(P_{\Ad}, \mathrm{Lie}(\Ad(G)))$ defines a flat connection on $P_{\Ad}$ with trivial holonomy and $s_0$ is  
	$\overline\omega_0$-horizontal since $s_0^*\overline\omega_0=0$, because $\pi_2\circ\varphi_{s_0}\circ s_0$ has constant value the identity element $e\in\Ad(G)$. Moreover, it is easy to show that for any $q_H(g)\in\Ad(G)$ if we consider the section $s_0\cdot q_H(q)$ then repeating the process we would  obtain the same connection $\overline\omega_0$ because $\theta$ is left invariant. Thus, sending the class $[s_0]\in\Gamma(M,P_{\Ad})/\Ad(G)$ to $\overline\omega_0=\varphi_{s_0}^*(\pi_2^*\theta)$ we obtain the inverse mapping $\phi_0^{-1}\colon \Gamma(M,P_{\Ad})/\Ad(G)\xrightarrow{\sim}\mathcal A_0(P_{\Ad})$. 
\end{proof}

Moreover, it holds:

\begin{Cor}
The space $\mathcal A_H(P)$  of central connections  on a principal $G$-bundle $\pi:P\longrightarrow M$ whose 
holomomy is contained in $H$  admits a parametrization  $$\widehat\phi_H\colon  \Omega^1(M,Z(\g))\times \cin(M,\Ad(G))/\Ad(G)\xrightarrow{\sim} \mathcal A_H(P).$$
\end{Cor}

\begin{proof}
There is  a commutative diagram \[\begin{tikzcd}
	G && \Aut\g  \\
	\\
	& \Ad(G) &
	\arrow["\Ad", from=1-1, to=1-3]
	\arrow["q_H"', from=1-1, to=3-2]
	\arrow["\overline{\Ad}"', from=3-2, to=1-3]
\end{tikzcd}\]and the quotient map $q\colon P\to P_{\Ad}$ induces a natural isomorphism of vector bundles over $M$  $$q_{\ad P}\colon \ad P=P\times_{\Ad}\mathfrak g\xrightarrow{\sim} P_{\Ad}\times_{\overline{\Ad}}\mathfrak g$$ between the corresponding associated vector bundles given by $q_{\Ad}([p,\xi]_P)=[q(p),\xi]_{P_{\Ad}}$ and whose inverse is $(q_{\Ad})^{-1}([q(p),\xi]_{P_{\Ad}})=[p,\xi]_P$. In a similar way there exists a natural isomorphism of vector bundles $q_{Z(\ad P)}\colon Z(\ad P)=P\times_{\Ad}Z(\g)\xrightarrow{\sim} P_{\Ad}\times_{\overline\Ad}Z(\g)$ that is induced by $q_{\ad P}$. Therefore, any section $s_0\in\Gamma(M,P_{\Ad})$ produces a trivialization $\varphi_{s_0,\ad P}\colon \ad P\xrightarrow{\sim} M\times \mathfrak g$ given by $\varphi_{s_0,\Ad}([p,\xi]_P)=(\pi(p),\overline{\Ad}(\delta_{P_{\Ad}}(s_0(\pi(p)),q(p))(\xi))$, where $\delta_{P_{\Ad}}\colon P_{\Ad}\times_MP_{\Ad}\to G$ is the difference morphism of the principal $\Ad(G)$-bundle $P_{\Ad}$. The inverse trivialization is $(\varphi_{s_0,\Ad})^{-1}(x,\xi)=(q_{\Ad})^{-1}([s_0(x),\xi]_{P_{\Ad}})$.  In a similar way we get a trivialization $\varphi_{s_0,Z(\ad P)}\colon Z(\ad P)\xrightarrow{\sim} M\times Z(\mathfrak g)$.  It follows immediately that there are identifications $\phi_{Z(\g)}\colon \Omega^1(M,Z(\g))\xrightarrow{\sim}\Omega^1(M,Z(\ad P))$ and  $\phi_{\Ad(G)}\colon \cin(M,\Ad(G))/\Ad(G)\xrightarrow{\sim} \Gamma(M,P_{\Ad}))/\Ad(G).$ Therefore we conclude by Theorem   \ref{teo:parametrizacion-conexiones-centrales-holonomia-H} and Proposition \ref{pro:parametrizacion-conexiones-holonomia-trivial}.
\end{proof}

We finish this section providing an explicit characterization of $\mathcal A_H(P)$. Recall that a connection $\omega$ on a principal $G$-bundle $\pi\colon P\to M$ given $p\in P$ with $x=\pi(p)\in M$, induces a natural surjective group homomorphism $$\rho_{(P,\omega),p}\colon \pi_1(M,x)\to \pi_0(\mathrm{Hol}_p(P,\omega))=\mathrm{Hol}_p(P,\omega)/\mathrm{Hol}^\circ_p(P,\omega)$$ that is called the \emph{discrete monodromy representation} of the connection $\omega$ at the point $p\in P$, see \cite[Chapter II, Theorem 4.2]{kobayashi1963foundations}.  

If $\omega\in\mathcal A_\mathfrak{z}(P)$ is a central connection, bearing in mind that $\mathrm{Lie}(C_G(G^{\circ}))=Z(\g)$, then by the Ambrose-Singer Theorem, \cite[Chapter II, Theorem 8.1]{kobayashi1963foundations}, one immediately checks that $$\mathrm{Hol}^{\circ}_p(P,\omega) \subseteq
Z(G^{\circ})^{\circ} = C_G(G^{\circ})^{\circ} \subseteq C_G(G^{\circ}).$$ Since $\mathrm{Hol}^{\circ}_p(P,\omega) \subseteq C_G(G^{\circ}) = \ker(\Ad)$, the restriction of the adjoint representation to the holonomy group $\Ad
\colon \mathrm{Hol}_p(\omega) \to \Ad(G)\subset\Aut(\g)$ kills
$\mathrm{Hol}^{\circ}_p(\omega)$ and therefore descends to the component group 
$\overline\Ad\colon \pi_0(\mathrm{Hol}_p(\omega))=\mathrm{Hol}_p(\omega)/\mathrm{Hol}^{\circ}_p(\omega)\to\Ad(G)$; composing it with the
discrete monodromy representation  $\rho_{(P,\omega),p}$ gives a well-defined
representation
\[
\rho_{(P,\omega),p}^{\Ad} \colon \pi_1(M,x) \longrightarrow \Ad(G), \qquad
\rho_{(P,\omega),p}^{\Ad}([\gamma]) := \overline\Ad(a_\gamma),\quad a_\gamma=\rho_{(P,\omega),p}([\gamma]), 
\]
that is called the \emph{adjoint monodromy representation} of the central
connection $\omega$ at the point $p\in P$.

\begin{thm}[Holonomy criterion for central connections]
\label{thm:holonomycentralizer}
If $\omega\in\mathcal A_\mathfrak{z}(P)$ is a central connection, then
\[
\mathrm{Hol}_p(\omega) \subseteq C_G(G^{\circ})
\quad \Longleftrightarrow \quad
\rho_{(P,\omega),p}^{\Ad} \text{ is the trivial representation, i.e. } \overline\Ad(a_\gamma) =
\mathrm{Id}_{\g}, \ \ \forall\, [\gamma] \in \pi_1(M,x).
\]
\end{thm}

\begin{proof}
Since the discrete monodromy representation $\rho_{(P,\omega),p}\colon \pi_1(M,x)\to \pi_0(\mathrm{Hol}_p(P,\omega))$ is surjective, the holonomy group $\mathrm{Hol}_p(P,\omega)$ is generated, as a group, by
$\mathrm{Hol}^{\circ}_p(P,\omega)$ together with representatives $\{a_\gamma :
[\gamma] \in \pi_1(M,x)\}$. As we have seen above
$\mathrm{Hol}^{\circ}_p(P,\omega) \subseteq \ker(\Ad)$, hence we have
\[
\mathrm{Hol}_p(\omega) \subseteq \ker(\Ad)
\iff
\overline\Ad(a_\gamma) = \mathrm{Id}_{\g} \ \text{ for every representative } a_\gamma,
\]
which is exactly the statement that $\rho_{(P,\omega),p}^{\Ad}$ is trivial. Since $\ker(\Ad) =
C_G(G^{\circ})$, this proves the equivalence.
\end{proof}

\begin{Cor}[Simply connected base]
\label{cor:simplyconnected}
If $M$ is simply connected, then for
every central connection $\omega\in\mathcal A_\mathfrak{z}(P)$ one has automatically $\mathrm{Hol}_p(\omega) =
\mathrm{Hol}^{\circ}_p(\omega) \subseteq C_G(G^{\circ})$. Therefore,  over a simply connected base one has the equality $\mathcal A_H(P)=\mathcal A_\mathfrak{z}(P)$.
\end{Cor}

\begin{Cor}[Trival adjoint group]\label{cor:trivial-adjoint-group}
If $G$ has trivial adjoint group, $\Ad(G)=\Id_\g$, then for
every central connection $\omega\in\mathcal A_\mathfrak{z}(P)$ one has automatically $\mathrm{Hol}_p(\omega) \subseteq C_G(G^{\circ})$ and therefore in this case one has the equality $\mathcal A_H(P)=\mathcal A_\mathfrak{z}(P)$.
\end{Cor}

Let us consider the adjoint exact sequence; that is, the natural short exact sequence of Lie groups $$1\to C_G(G^{\circ})\xrightarrow{\iota} G\xrightarrow{\Ad}\Ad(G)\to 1.$$
\begin{Cor}[Necessary topological condition]
\label{cor:necessarypi0}
If $\mathrm{Hol}_p(\omega) \subseteq C_G(G^{\circ})$, then the composition
\[
\varphi=\pi_0(\Ad)\circ j\circ  \rho_{(P,\omega),p}\colon \pi_1(M,x) \xrightarrow{\ \rho_{(P,\omega),p}\ }
\pi_0(\mathrm{Hol}_p(P,\omega))
\overset{j}{\hookrightarrow} \pi_0(G) \xrightarrow{\ \pi_0(\Ad)\ }
\pi_0\bigl(\Ad(G)\bigr)
\]
is trivial. If in addition $G^{\circ}$ is abelian (equivalently, $Z(G^{\circ})
= G^{\circ}$), then the converse also holds; that is,  $\mathrm{Hol}_p(P,\omega) \subseteq
C_G(G^{\circ})$ if and only if the composition $\varphi$ is trivial. \end{Cor}

\begin{proof} Applying the $\pi_0$-functor to the adjoint exact sequence gives rise to the long exact sequence \[
 1 \to \pi_0\bigl(Z(G^{\circ})\bigr) \xrightarrow{\ \delta\ }
\pi_0\bigl(C_G(G^{\circ})\bigr) \xrightarrow{\pi_0(\iota)} \pi_0(G) \xrightarrow{\pi_0(\Ad)} \pi_0\bigl(\Ad(G)\bigr) \to
1.
\]

Necessity is immediate: if $a_\gamma \in C_G(G^{\circ})$ for every $\gamma$,
then certainly its class in $\pi_0(G)$ lies in $\varpi(C_G(G^{\circ})) =
\ker\bigl(\pi_0(G) \to \pi_0(\Ad(G))\bigr)$, where $\varpi\colon G\to\pi_0(G)$ is the natural quotient map, so $\varphi$ is identically $[\Id_\g]\in\pi_0(\Ad(G))$.

For the converse, assuming $G^{\circ}$ is abelian, suppose the composition is trivial, so for each $\gamma$, $a_\gamma G^{\circ} \in \varpi(C_G(G^{\circ}))$, i.e.\ $a_\gamma = c\cdot x$ for some $c \in C_G(G^{\circ})$ and $x \in
G^{\circ}$. Then $\Ad(a_\gamma) = \Ad(c)\Ad(x) = \Ad(x)$, since $\Ad(c) =\mathrm{Id}_\g $. If $G^{\circ}$ is abelian then $Z(G^{\circ}) = G^{\circ}$, so $G^{\circ} \subseteq C_G(G^{\circ}) = \ker(\Ad)$, giving $\Ad(x) = \mathrm{Id}_\g $ as well; hence $\Ad(a_\gamma) = \mathrm{Id}_\g $ for every $\gamma$, and Theorem~\ref{thm:holonomycentralizer} gives $\mathrm{Hol}_p(\omega) \subseteq C_G(G^{\circ})$.
\end{proof}

\begin{Rem}
In general (i.e.\ without assuming that $G^{\circ}$ is abelian), triviality of the composition $\varphi$ is necessary in order that $\mathrm{Hol}_p(\omega) \subseteq C_G(G^{\circ})$ but \emph{not} sufficient.
\end{Rem}

\subsection{Conditions on $\beta$}

Now we proceed to analyze the necessary conditions on $\beta$ assuming the results we have already obtained for $\omega$.	

	\begin{thm}\label{teo:Kaluza-Klein-total-invariant}
		Let $\pi:(P,\widehat g)\longrightarrow (M,\overline g)$ be a Kaluza-Klein principal $G$-bundle with $\widehat g=\Psi^{-1}(\omega,\beta,\overline g)$ and $M$ connected. The Kaluza-Klein metric  $\widehat g$ is maximally adjoint-symmetric   if and only $(\ad P,\nabla^\ad)$ is a flat vector bundle with trivial holonomy and for every $p\in P$, the metric $\beta_p$ is $\mathrm{ad}$-invariant (i.e for every $\xi\in\g$ the map $\mathrm{ad}_{\xi}$ is $\beta_p$-skew-symmetric); that is $$\beta_p([\xi,\xi_1],\xi_2)+\beta_p(\xi_1,[\xi,\xi_2])=0,\quad\quad \xi_1,\xi_2\in\mathfrak{g}.$$  Furthermore, the fibers of $\pi$ are totally geodesic, (i.e $\bm{T}=0$) if and only if $\nabla^\ad$ is a Riemannian connection on $(\ad P,\g_\ad)$. In this case, $g_\ad$, or equivalently $\beta$, admits global parallel orthonormal frames and any two of these are related by an element of the orthogonal group ${O}(d,\R)$, where $d=\dim\mathfrak g$.
	\end{thm}
	
	\begin{proof} By Remark \ref{obs:maximally-adjoint-symmetric} we have that $\widehat g$ is maximally adjoint-symmetric if and only if there is an equality $\mathfrak{R}(P,\widehat g)= H^0(M,\ad P)^{\nabla^\ad}$ of vector spaces of dimension $\dim\mathfrak g$.  Therefore if we assume that $\widehat g$ is maximally adjoint-symmetric it follows that $\dim  H^0(M,\ad P)^{\nabla^\ad}=\dim\mathfrak g$ and Theorem \ref{teo:connections-central-holonomy} implies that $(\ad P,\nabla^\ad)$ is a flat vector bundle with trivial holonomy. Moreover, in the proof of that theorem  we have seen that   the parallel translation of a basis $\{\xi_a\}_{a=1}^d$ of $(\ad P)_x\simeq \g$  produces a $\nabla^\ad$-flat frame $\{{\boldsymbol{\xi}}_a\}_{a=1}^d$ for $\ad P$. Since, $\mathfrak{R}(P,\widehat g)= H^0(M,\ad P)^{\nabla^\ad}$, we conclude that for each $a$ one has  $\boldsymbol{\xi}_a\in \mathfrak{R}(P,\widehat g)$ and therefore by part 2.a of Theorem  \ref{teo:Killing-vector-fields}  it follows that $$\beta_p([\boldsymbol{\xi}_a(p),\xi_1],\xi_2)+\beta_p(\xi_1,[\boldsymbol{\xi}_a(p),\xi_2])=0,\quad\quad \xi_1,\xi_2\in\mathfrak{g}.$$ Since $\{{\boldsymbol{\xi}}_a(p)\}_{a=1}^d$ is a basis of $\mathfrak g$, we conclude that $\beta_p$ is $\ad$-invariant. One proves the converse implication in a similar way.
	
	Hence we only need to prove the last claim. Let us recall that by \cite[Theorem 10]{BLATP} the condition $\bm{T}=0$ is equivalent to $d^\omega\beta =0$ or what is the same $\nabla^\ad g_\ad=0$. Thus $(\ad P,g_\ad,\nabla^\ad)$ is a Riemannian vector bundle and therefore parallel transport is isometric. Proceeding once again as in the proof of Theorem \ref{teo:connections-central-holonomy}, we obtain a  parallel orthonormal frame $\{s_{\boldsymbol{\xi_1}},\ldots,s_{\boldsymbol{\xi_d}}\}$  in $\ad P$ for $\nabla^\ad$.  Since $$\pi^*[g_\mathrm{ad}(s_{{\boldsymbol{\xi}}_i}, s_{{\boldsymbol{\xi}}_j})]=\beta(\boldsymbol{\xi}_i, \boldsymbol{\xi}_j),$$ it follows that $\{\boldsymbol{\xi_1},\ldots,\boldsymbol{\xi_d}\}$ is a global orthonormal frame for $\beta$. The last claim follows easily.
	\end{proof}
	
	\begin{Cor}\label{cor:simetria-maxima-si-G-tiene-grupo adjunto-trivial}
		Let $\pi:(P,\widehat g)\longrightarrow (M,\overline g)$ be a Kaluza-Klein principal $G$-bundle   with $M$ connected and $\widehat g=\Psi^{-1}(\omega,\beta,\overline g)$. If $G$ has trivial adjoint group, then it holds $\dim \mathfrak{R}(P,\widehat g)=\dim\mathfrak{g}.$ Therefore, if $G$ has trivial adjoint group, then any Kaluza-Klein  principal $G$-bundle $(P,\widehat g)$ is maximally adjoint-symmetric.
	\end{Cor}
	
	\begin{proof}
	Since $G$ has trivial adjoint group, the covariant differential on $\Omega^\bullet(P,\g)$ reduces to the exterior differential $d^\omega=d$, the adjoint bundle is trivial $\ad P=M\times \g\to M$ and thus $\nabla^\ad$ is the trivial connection and $(\ad P,\nabla^\ad)$ is a flat vector bundle with trivial holonomy. Hence, every element of $\g$ defines a covariantly constant section of $\ad P$. Since $M$ is connected we have $\dim  H^0(M,\ad P)^{\nabla^\ad}=\dim\mathfrak g$.  On the other hand, since $G$ has trivial adjoint group, the $\ad$-invariance of $\beta$ is automatic. Therefore,  we conclude by Theorem \ref{teo:Kaluza-Klein-total-invariant}. 
	\end{proof}
	
\begin{thm}\label{teo:estructura-metricas-alg-Lie}
If  a Kaluza-Klein principal $G$-bundle $\pi:(P,\widehat g)\longrightarrow (M,\overline g)$ with $\widehat g=\Psi^{-1}(\omega,g_\ad,\overline g)$ is maximally adjoint-symmetric, that is $\dim \mathfrak{R}(P,\widehat g)=\dim\mathfrak{g}$, then it holds:
\begin{enumerate}
\item The Lie algebra 	$\g$ is compact and thus there is a decomposition into a direct sum of Lie algebras $$\g=Z(\g)\oplus[\g,\g]=Z(\g)\oplus\g_1\oplus\cdots\oplus\g_r$$ where $r$ is the semisimple rank of $\g$ and each factor $\g_1,\ldots,\g_r$ is a simple Lie algebra. 
\item The space $\mathrm{Met}(\g)^\ad$ of positive definite $\ad$-invariant inner products on $\g$ is $$\mathrm{Met}(\g)^\ad=S^2_+(Z(\g)^*)\times\R^+ \cdot B_1\times\cdots \times \R^+\cdot B_r$$ where $S^2_+(Z(\g)^*)$ is the open convex cone of positive definite inner products on $Z(\g)$ and for each $1\leq i\leq r$, the positive inner product $B_i=-K_i$ is minus the Killing form of $\g_i$.
\end{enumerate}

Moreover, there is a global parallelization $\mathbf{P}\colon M\times S^2(\g^*)\xrightarrow{\sim} S^2((\ad P)^*)$ and the space of metrics $\{g_\ad\}$ on the adjoint bundle $\ad P$ such that $\widehat g=\Psi^{-1}(\omega,g_\ad,\overline g)$ verifies $\dim \mathfrak{R}(P,\widehat g)=\dim\mathfrak{g}$ gets identified with  $$\cin(M,S^2_+(Z(\g)^*)\times (\R^+)^r)\simeq\cin (M,\mathrm{Met}(\g)^\ad)\xrightarrow[\sim]{\mathbf{P}}\Gamma(M,[\mathrm{Met}(\ad P)]^\ad).$$ Among these, the metrics that make the fibers of $\pi$ totally geodesic (i.e $\bm{T}=0$) are those coming from locally constant maps; that is, on every connected component on $M$ they are given by $\mathbf{P}(\mathrm{Met}(\g)^\ad)$.
\end{thm}

\begin{proof}
If $\dim \mathfrak{R}(P,\widehat g)=\dim\mathfrak{g}$, we have seen in Corollary \ref{cor:dimesion-bound-G-invariant-vertical-Killing-vector-fields} that for every $p\in P$ the positive definite inner product $\beta_p$ is $\ad$-invariant. It is well known that a real Lie algebra is compact if and only if it admits an $\ad$-invariant positive definite inner product and this is equivalent to the claimed decomposition, see for instance \cite[Theorem p. 194]{Poor}.	 Therefore, the proof of part 1 is completed. Part 2 follows from \cite[Corollary p. 194]{Poor} if we take into account that every simple factor $\g_i$ is an irreducible $\ad$-representation and thus by Schur Lemma it follows that it has a one dimensional space of ad-invariant metrics that are just the positive multiples of minus the Killing form.

For the last claim, recall that by \cite[Lemma 2]{BLATP} one has $$S^2((\mathrm{ad}P)^*)\simeq S^2((P\times_{\Ad}\mathfrak g)^*)\simeq S^2(P\times_{\Ad^*}\mathfrak g^*)\simeq P\times_{S^2(\Ad^*)} S^2(\mathfrak g^*),$$ whence $$\Gamma(M,S^2((\mathrm{ad}P)^*))\simeq\Gamma(M, P\times_{S^2(\Ad^*)} S^2(\mathfrak g^*))=C^\infty(P,S^2(\mathfrak g^*))^G.$$ Since $\dim \mathfrak{R}(P,\widehat g)=\dim\mathfrak{g}$, by Theorem \ref{teo:central-connections} the adjoint bundle $\ad P$ has trivial holonomy, hence the same is true for $S^2((\ad P)^*)$  and thus, by the proof of Theorem \ref{teo:central-connections}, it admits a global parallelization $$\mathbf{P}\colon M\times S^2(\g^*)\xrightarrow{\sim} S^2((\ad P)^*)$$ obtained by considering a base point $x_0\in M$ and parallel translating the elements of $S^2(\g^*)$. Therefore, there is an isomorphism of $\cin(M)$-modules $$\mathbf{P}\colon \cin(M,S^2(\g^*))\xrightarrow{\sim} \Gamma(M,S^2((\ad P)^*))$$ that associates to $\boldsymbol{g}\in\cin(M,S^2((\ad P)^*))$ the section $g_\ad=\mathbf{P}(\boldsymbol{g})\in \Gamma(M,S^2((\ad P)^*))$ such that $$(g_\ad)_x=\mathbf{P}(\boldsymbol{g})(x):=\mathbf{P}(x,\boldsymbol{g}(x)).$$ By restriction we get an identification  
$$\mathbf{P}\colon \cin(M,\mathrm{Met}(\g))\xrightarrow{\sim}\Gamma(M,\mathrm{Met}(\ad P)).$$
 Moreover, since parallel transport on the adjoint bundle is compatible with its Lie algebra bundle structure, if $\boldsymbol{g}$ is $\ad$-invariant, $\boldsymbol{g}\in S^2(\g^*)^\ad$, then $g_\ad=\mathbf{P}(\boldsymbol{g})\in \Gamma(M,S^2((\ad P)^*))$ is also $\ad$-invariant, therefore we have identifications $$ \mathbf{P}\colon \cin(M,S^2(\g^*)^\ad)\xrightarrow{\sim}\Gamma(M,[S^2((\ad P)^*)]^\ad),\quad \mathbf{P}\colon \cin(M,\mathrm{Met}(\g)^\ad)\xrightarrow{\sim}\Gamma(M,[\mathrm{Met}(\ad P)]^\ad).$$
In particular, applying $\mathbf{P}$ to any   $\mathbf{g}\in S^2(\g^*)$ considered as a constant map  we obtain a bilinear form  $g_\ad=\mathbf{P}(\mathbf{g})\in \Gamma(M,S^2((\ad P)^*))$  that is $\nabla^\ad$-parallel, $\nabla^\ad g=0$. Notice, that the subspace of inner products $\mathrm{Met}(\g)$ is an open convex cone  of $S^2(\g^*)$. Whence we can chose a basis $\mathbf{B}=\{\mathbf{g}^i\}_{i=1}^b$ of $S^2(\g^*)$, with $b=\frac{d(d+1)}{2}$, whose elements are in $\mathrm{Met}(\g)$. Therefore, any bilinear  form $g_\ad$ on $\ad P$ can be expressed $$g_\ad=\sum_{i=1}^b f_i\, g^i_\ad=\sum_{i=1}^b f_i\, \mathbf{P}(\mathbf{g}^i_\ad),\quad\quad f_i\in\cin(M),$$ and $\nabla^\ad g_\ad=0$ if and only if $df_i=0$; that is, if and only if every $f_i$ is locally constant.  
Bearing in mind the description of the convex cone $\mathrm{Met}(\g)^\ad$ given above, we have an identification $$\cin(M,S^2_+(Z(\g)^*)\times (\R^+)^r)\simeq\cin (M,\mathrm{Met}(\g)^\ad)\xrightarrow[\sim]{\mathbf{P}}\Gamma(M,[\mathrm{Met}(\ad P)]^\ad).$$
According to \cite[Theorem 10]{BLATP}, the Kaluza-Klein metric $\widehat g=\Psi^{-1}(\omega,g_\ad,\overline g)$ makes the fibers of $\pi$ totally geodesic, if and only if $\nabla^\ad g_\ad=0$. Proceeding as above, it is clear that the metrics $g_\ad\in \Gamma(M,[\mathrm{Met}(\ad P)]^\ad)$ that are $\nabla^\ad$-parallel are those coming from locally constant maps to $\mathrm{Met}(\g)^\ad$ and the proof is finished.\end{proof}

Summarizing all our previous findings, Theorems \ref{teo:central-connections}, \ref{teo:caracerizattion-connections-with-maximal-covarantly-constant-sections}, \ref{teo:Kaluza-Klein-total-invariant}, \ref{teo:estructura-metricas-alg-Lie}, we obtain the following key result characterizing the existence of Kaluza-Klein metrics $\widehat g$ that are maximally adjoint-symmetric ;  that is, those $\widehat g$ that possess the maximum possible number of $G$-invariant vertical $\widehat g$-Killing vector fields, (i.e  $\dim \mathfrak{R}(P,\widehat g)=\dim\mathfrak{g}$). We also describe the parametrization of the space formed by these metrics.

\begin{thm}\label{teo:parametrizacion-metricas-Kaluza-Klein-con-simetria-maximal} A principal $G$-bundle $\pi\colon P\to M$ admits a maximally adjoint-symmetric Kaluza-Klein metric if and only if $P$ admits a reduction to $H=C_G(G^\circ)$ and the Lie algebra $\g$ of $G$ is compact.

Assuming that these conditions hold, the space $\mathrm{Met}_{KK}(P,\g)$  of maximally adjoint-symmetric Kaluza-Klein metrics on $P$ is the subspace of $\mathrm{Met}_{KK}(P)$ that via the $\Aut(P)$-equivariant isomorphism of Theorem \ref{teo:metricas-fibrado-adjunto} \begin{eqnarray*}
\Psi:\mathrm{Met}_{KK}(P) &\overset{\sim}{\longrightarrow} & \mathcal{A}(P)\times C^\infty(P,\mathrm{Met}(\mathfrak g))^G\times \mathrm{Met}(M)  \\ 
\widehat{g}\quad &\longmapsto & \quad (\omega,\quad \quad\quad\quad  \quad\beta,\quad \quad \quad\quad\quad \overline{g})
\end{eqnarray*} corresponds to $$ \mathcal A_H(P)\times \cin(M,\mathrm{Met}(\g)^\ad)\times\mathrm{Met}(M),$$ where the space $\mathcal A_H(P)$ of central connections with holonomy in $H=C_G(G^{\circ})$ is parametrized by    $$  \Omega^1(M,Z(\ad P))\times \mathcal A_0(P_{\Ad})\simeq  \Omega^1(M,Z(\g))\times \cin(M,\Ad(G))/\Ad(G).$$ Moreover,  the space $\mathrm{Met}(\g)^\ad$ is the product of an open convex cone of dimension $c=\dim Z(\g)$ with $(\R^+)^r$, where $r$ is the semisimple rank of $\g$. Furthermore, the subspace of all Kaluza-Klein metrics that also make the fibers of $\pi$ totally geodesic (i.e., $\bm{T}=0$) corresponds in the above parametrization to replacing $\cin(M,\mathrm{Met}(\g)^\ad)$ with its subspace  $\mathrm {LC}(M,\mathrm{Met}(\g)^\ad)$ given by locally constant maps.\end{thm}

\begin{Cor}\label{cor:reduction-to-center}
If $G$ is a connected Lie group, then a principal $G$-bundle $\pi\colon P\to M$ admits a maximally adjoint-symmetric Kaluza-Klein metric if and only if $P$ admits a reduction to the center $Z(G)$ and the Lie algebra $\g$ of $G$ is compact.	
\end{Cor}
Bearing in mind Corollary \ref{cor:trivial-adjoint-group-maximally-covariantly-constant-sections-adjoint-bundle} and the fact that Lie groups with trivial adjoint group have abelian Lie algebra, we immediately get:
\begin{Cor}\label{cor:existence-MASKKM-if-G-has-trivial-adjoint-group}
If $G$ is a Lie group with trivial adjoint group, $\Ad(G)=\Id_\g$, then  any  Kaluza-Klein metric on  a principal $G$-bundle Let $\pi\colon P\to M$ over a  connected manifold  is maximally adjoint-symmetric.\end{Cor}

\section[Noether invariants for maximally symmetric Kaluza-Klein metrics]{Noether invariants for maximally adjoint-symmetric Kaluza-Klein metrics}	

Applying  together Theorems \ref{teo:simetrias-infintesimales-e-invariantes-Noether-fibrados-Kaluza-Klein}, \ref{teo:Killing-vector-fields} to the subspace of vertical Killing vector fields $\mathfrak{R}(P,\widehat g)$  we get the following:

\begin{Cor}\label{cor:Noether-invariantes}
	Let $\pi:(P,\widehat g)\longrightarrow (M,\overline g)$ be a Kaluza-Klein principal $G$-bundle. If  $\widetilde{\Phi}: (N,g)\longrightarrow (P,\widehat{g})$ is a harmonic map, then for any  ${\boldsymbol{\xi}}\in\mathfrak{R}(P,\widehat g)$ the Noether conserved current associated to $\widetilde{\boldsymbol{\xi}}\in\X^\mathcal{V}(P)^G$ along $\widetilde\Phi$ gets identified with the  $g$-divergence free vector field $$p_g^{-1}\left(\widetilde\Phi^*\left(i_{\widetilde{\boldsymbol{\xi}}}\widehat g\right)\right)\in\X(N).$$ 
 \end{Cor}
 
 Thanks to Proposition \ref{pro:Lorentz-strength} there is a  finite family $\{\widetilde{\boldsymbol{\xi}}_a\in\X^\mathcal{V}(P)^G\}_{a=1}^k$ such that   \begin{align*}
         \tau(\Phi)=-\sum_{a=1}^k     [\Phi^*(\mathscr{F}_\omega^a)](p_g^{-1}(\widetilde\Phi^*[p_{\widehat g}(\widetilde{\boldsymbol{\xi}}_a)]))-\pi_{*}\left(\Tr_g\big[\widetilde{\Phi}^{*}\bm{T}\big]\right).
     \end{align*}
     
    In view of this expression for the tension field, bearing in mind Corollary \ref{cor:Noether-invariantes}, and in order to decide whether the Kalauza-Klein miracle holds,  we ask ourselves the following:
    
\noindent \textbf{Question:} \emph{Is it possible to express the tension field $\tau(\Phi)$ in a way such that all the intervening  vector fields $p_g^{-1}(\widetilde\Phi^*[p_{\widehat g}(\widetilde{\boldsymbol{\xi}}_a)])$ are Noether conserved currents?} 

 That is, we ask if every $G$-invariant vertical vector field $\widetilde{\boldsymbol{\xi}}_a$  is a $\widehat g$-Killing vector field (i.e $\widetilde{\boldsymbol{\xi}}_a\in \mathfrak{R}(P,\widehat g)$). If  this is the case, thanks to Corollary \ref{cor:dimesion-bound-G-invariant-vertical-Killing-vector-fields}, one necessarily has $k\leq\dim\mathfrak{g}$. This is an improvement with respect to Proposition \ref{pro:Lorentz-strength}, were $k$ was just finite.

On the other hand, notice that in Proposition  \ref{pro:Lorentz-strength} the expression  for the Lorentz strength endomorphism $\mathscr{F}_\omega=\sum_{a=1}^k\mathscr{F}_{\omega}^a\otimes \widetilde{\boldsymbol{\xi}}_a$ is in principle not necessarily unique. Hence,  it may be  difficult to decide whether such a factorization of the Lorentz strength endomorphism exists with every $\widetilde{\boldsymbol{\xi}}_a\in \mathfrak{R}(P,\widehat g)$. 
    
Nevertheless, using  the results proved in the previous section, we can provide sufficient conditions that guarantee the existence of such factorizations for maximally adjoint-symmetric Kaluza-Klein. The key for that lies in the fact that by Theorem \ref{teo:Killing-vector-fields}  every $G$-invariant Killing vertical vector field gets identified with a covariantly constant section of the adjoint bundle. 
    
    \begin{thm}\label{teo:Kaluza-Klein-miracle}
    	Let $\pi:(P,\widehat g)\longrightarrow (M,\overline g)$ be a Kaluza-Klein principal $G$-bundle such that $\widehat g=\Psi^{-1}(\omega,\beta,\overline g)$. 
If $\hat g$ is maximally adjoint-symmetric (i.e if $\dim \mathfrak{R}(P,\widehat g)=\dim\mathfrak{g}$) and  $c=\dim Z(\g)$,  then for any $\nabla^\ad$-parallel frame $\mathcal R=\{\boldsymbol{\zeta}_1,\ldots,\boldsymbol{\zeta}_c\}$ of the center adjoint bundle  $Z(\ad P)$ one has the following  expressions:
\begin{enumerate}
	\item Curvature of $\omega$. $$\Omega^\omega= \sum_{a=1}^c\pi^*\Omega^a_{\omega}\otimes\widetilde{\boldsymbol{\zeta}}_a.$$
	\item Lorentz endomorphism. $$\mathscr{F}^\omega= \sum_{a=1}^c\left(p_{\widehat g}^{-1}\circ p_{\pi^*\Omega^a_{\omega}}\right)\otimes\widetilde{\boldsymbol{\zeta}}_a=\sum_{a=1}^c\mathscr{F}^{\omega,a}\otimes \widetilde{\boldsymbol{\zeta}}_a.$$
	\item Faraday form. $$\Omega_\omega= \sum_{a=1}^c\Omega_{\omega}^a\otimes\widetilde{\boldsymbol{\zeta}}_a.$$
\item Lorentz strength endomorphism. $$\mathscr{F}_\omega= \sum_{a=1}^c\left(p_{\overline g}^{-1}\circ p_{\Omega_{\omega}^a}\right)\otimes\widetilde{\boldsymbol{\zeta}}_a=\sum_{a=1}^c\mathscr{F}_{\omega}^a\otimes \widetilde{\boldsymbol{\zeta}}_a.$$
\end{enumerate} In this case,  if $\widetilde{\Phi}: (N,g)\longrightarrow (P,\widehat{g})$ is a horizontally harmonic map and $\Phi=\pi\circ\widetilde\Phi$, then one has \begin{align*}
         \tau(\Phi)=-\sum_{a=1}^c     [\Phi^*(\mathscr{F}_\omega^a)](\bm{K}_a)-\pi_{*}\left(\Tr_g\big[\widetilde{\Phi}^{*}\bm{T}\big]\right)
     \end{align*} where the vector field $$\bm{K}_a=p_g^{-1}(\widetilde\Phi^*[p_{\widehat g}(\widetilde{\boldsymbol{\zeta}}_a)])\in\X(N)$$ represents the conserved current along $\widetilde\Phi$ defined by the Noether invariant associated to the $G$-invariant vertical $\widehat g$-Killing vector field $\widetilde{\boldsymbol{\zeta}}_a\in\X^\mathcal{V}(P)^G$. Moreover, each Faraday $2$-form $\Omega_\omega^a$ is closed; that is,   $$d \Omega_\omega^a=0.$$
\end{thm}

\begin{proof}
By Corollary \ref{cor:dimesion-bound-G-invariant-vertical-Killing-vector-fields} and Theorem \ref{teo:central-connections}, the hypothesis made implies that $\omega$ is a central connection and $(Z(\ad P),\nabla^\ad)$  is a flat bundle with trivial holonomy. Therefore, reasoning as in the proof of Theorem \ref{teo:connections-central-holonomy}, $Z(\ad P)$ admits a parallel frame $\mathcal R=\{\boldsymbol{\zeta}_1,\ldots,\boldsymbol{\zeta}_c\}$, where $c=\dim Z(\g)$. The natural isomorphism of $\cin(M)$-modules $\widetilde{(-)}\colon \Gamma(M,\ad P)\xrightarrow{\sim}\X^\mathcal{V}(P)^G$ identifies the Faraday $2$-form $\Omega_\omega$  with the $\ad P$-valued $2$-form $\widehat \Omega_\omega\in\Omega^2(M,\ad P)$ induced by the curvature $2$-form $\widehat\Omega^\omega\in\Omega^2(P,\g)$. That is, one has $$\Omega_\omega=\widetilde{(-)}\circ\widehat \Omega_\omega.$$ Since $\omega$ is a central connection, its curvature $\widehat\Omega^\omega\in\Omega^2(P,Z(\g))$ is $Z(\g)$-valued and therefore  $\widehat\Omega_\omega\in \Omega^2(M,Z(\ad P))$ takes values in the central adjoint bundle that is parallelized by the frame $\mathcal R$, thus $$\widehat \Omega_\omega= \sum_{a=1}^c\Omega_{\omega}^a\otimes{\boldsymbol{\zeta}}_a.$$ The expressions on 3 and 4 follow immediately.    Recalling  that given $D_1,D_2\in\X(M)$ one has \begin{align*}
 \Omega_\omega(D_1,D_2)=\Omega^\omega(D_1^h,D_2^h),
 \end{align*}a straightforward check  proves the expression in 1 and from it 2 follows immediately. The next claims follow
  from Proposition \ref{pro:Lorentz-strength}, Corollary \ref{cor:Noether-invariantes} and the expression we have obtained for the Lorentz strength endomorphism. Finally, the Bianchi identity for $\omega$ is equivalent to $d^{\nabla^\ad}\widehat \Omega_\omega=0$, where $d^{\nabla^\ad}$ is the covariant exterior differential of the connection $\nabla^\ad$ on $\ad P$. Therefore, we have  $$0=d^{\nabla^\ad}\widehat \Omega_\omega=d^{\nabla^\ad}\left(\sum_{a=1}^c\Omega_{\omega}^a\otimes{\boldsymbol{\zeta}}_a\right)=\sum_{a=1}^c\left\{ d\Omega^a_\omega\otimes {\boldsymbol{\zeta}}_a+ \Omega_{\omega}^a\otimes d^{\nabla^\ad}{\boldsymbol{\zeta}}_a\right\}=\sum_{a=1}^c d\Omega^a_\omega\otimes {\boldsymbol{\zeta}}_a,$$ where the last equality follows because $\mathcal R$ is a parallel frame. Whence,  $d\Omega^a_\omega =0$.

\end{proof}

\section[Symmetries of Kaluza-Klein harmonic maps]{Adjoint 
symmetries of Kaluza-Klein harmonic maps and generalized magnetic maps}
In this section we introduce several instances of symmetries for Kaluza-Klein harmonic maps. We start by considering the natural generalization of the classical example of geodesic curves. 

\begin{Ex}[Generalized magnetic curves]\label{ex:magnetic-curves}
    We consider an open subset $N=I\subset\mathbb{R}$ and  $g$ is the restriction to $I$ of the standard euclidean metric of $\mathbb R$. Let $\pi: (P,\widehat{g})\longrightarrow (M,\overline{g})$ be a Kaluza-Klein principal $G$-bundle. Let $\widetilde{\gamma}: (I,g)\longrightarrow (P,\widehat{g})$ be a geodesic curve on $P$, that is, $\nabla^{P}_{\dot{\widetilde{\gamma}}}\dot{\widetilde{\gamma}}=0$ with $\Dim P=m+d$. Therefore, the curve  $\gamma=\pi\circ\widetilde{\gamma}$ induced on $M$ is a generalized  magnetic map.   

The Euler-Lagrange equations satisfied by $\tilde\gamma$ are:
\begin{align}\label{tenshorver}
    \tau(\gamma)=\nabla^M_{\dot{\gamma}}\dot{\gamma} &=-\pi_{*}[\Tr_{g}(\widetilde{\gamma}^{*}\widehat{g}_{\mathscr{F}^{\omega}})]-\pi_{*}[\Tr_{g}(\widetilde{\gamma}^{*}\bm{T})],\quad  \quad \delta^{(\nabla^{N}, \widetilde\gamma^*{\nabla}^{P,\mathcal{V}})}(\widetilde{\gamma}^{*}\omega)=\omega[\Tr_{g}(\widetilde{\gamma}^{*}\bm{T})].
\end{align}

  Moreover, the Lorentz strength endomorphism can be written as a finite sum $$\mathscr{F}_\omega=\sum_{a=1}^k\mathscr{F}_{\omega}^a\otimes \widetilde{\boldsymbol{\xi}}_a,\quad \mathscr{F}_{\omega}^a\in T_1^1(M),\widetilde{\boldsymbol{\xi}}_a\in\X^\mathcal{V}(P)^G,$$ and the Euler-Lagrange equations are equivalent to  
\begin{align}\label{funda}
\nabla^M_{\dot{\gamma}}\dot{\gamma}=-\sum_{a=1}^{k}{\widetilde\gamma}^{\#}\widehat{g}({\widetilde\gamma}^{\#}\widetilde{\boldsymbol{\xi}}_a,\dot{\widetilde{\gamma}})\mathscr{F}^{a}_{\omega}(\dot{\gamma})-\pi_{*}[\bm{T}(\dot{\widetilde{\gamma}},\dot{\widetilde{\gamma}})],\quad  \quad \delta^{(\nabla^{N}, \widetilde\gamma^*{\nabla}^{P,\mathcal{V}})}(\widetilde{\gamma}^{*}\omega)=\omega[\Tr_{g}(\widetilde{\gamma}^{*}\bm{T})].
\end{align}
Moreover, if $\widetilde{\boldsymbol{\xi}}_a$ is a $\widehat g$-Killing vector field for each $a$ (this is the case, for instance,  if $G$ has trivial adjoint group by Proposition \ref{pro:Lorentz-strength}), then it is a Jacobi field along the geodesic $\widetilde\gamma$, whence   $$\bm{\kappa}_a:=-{\widetilde\gamma}^{\#}\widehat g({\widetilde\gamma}^{\#}\widetilde{\boldsymbol{\xi}}_a,\dot{\widetilde\gamma})$$ is constant and  therefore equations (\ref{funda}) become 
\begin{align}\label{magnegeo}
\nabla^M_{\dot{\gamma}}\dot{\gamma}=\sum_{a=1}^k\bm{\kappa}_a\cdot\mathscr{F}^a_{\omega}(\dot{\gamma})-\pi_{*}[\bm{T}(\dot{\widetilde{\gamma}},\dot{\widetilde{\gamma}})],\quad \ \quad \delta^{(\nabla^{N}, \widetilde\gamma^*{\nabla}^{P,\mathcal{V}})}(\widetilde{\gamma}^{*}\omega)=\omega[\bm{T}(\dot{\widetilde{\gamma}},\dot{\widetilde{\gamma}})].
\end{align}
The first of them is called the generalized-magnetic-like equation or the generalized-Lorentz-like equation. It generalizes the result obtained by R. Kerner, see \cite{kerner1968generalization}, where in this case $\bm{\kappa}_a$ is the  $a$-color charge to mass ratio sensed by the particle in its motion in $M$, $\mathscr{F}^a_{\omega}$ represents the $a$-color  Lorentz force-like associated with the metric $\overline{g}$ and the magnetic-like field $\Omega_\omega^a$ is the $a$-th component of the field strength $2$-form $\Omega_\omega$ of the gauge field associated to the Kaluza-Klein principal $G$-bundle. If all the charge to mass ratios vanish, $\bm{\kappa}_a=0$, then the generalized magnetic map $\gamma$ is uncharged.
 The system of equations (\ref{magnegeo}) is a generalization of Wong's equations, see the equivalences proved in \cite{Montgomery} for different ways of  expressing these equations.\end{Ex}

Notice that the existence of symmetries for a Kaluza-Klein harmonic map only depends on the underlying Kaluza-Klein principal $G$-bundle $\pi\colon P\to M$. In particular we are going to analyze the existence of maximally adjoint-symmetric Kaluza-Klein metrics for $G=U(m)$ and $G=SU(m)$.

\begin{Ex}[Unitary groups]It is well known that there exists an equivalence of categories between the category $\mathbf{Prin}({U(m)})$ of principal $U(m)$-bundles and the category $\mathbf{HVect}(m)$ of Hermitian vector bundles of rank $m$ defined by the association and unitary frame functors $$\mathbf{A}\colon \mathbf{Prin}({U(m)})\to \mathbf{HVect}(m),\qquad \mathbf{U}\colon \mathbf{HVect}(m)\to \mathbf{Prin}({U(m)})$$ defined by sending a principal $U(m)$-bundle $P$ to the unitary vector bundle $\mathbf A(P)=P\times_{U(m)}\mathbb C^m$ associated to the standard representation of $U(m)$ and mapping a Hermitian vector bundle $E$  to its unitary frame bundle $\mathbf{U}(E)$. 

Since $U(m)$ is a connected compact Lie group, it follows from Corollary \ref{cor:reduction-to-center} that a principal $U(m)$-bundle $\pi\colon P\to M$ admits a maximally adjoint-symmetric Kaluza-Klein metric if and only if $P$ reduces to the center $Z(U(m))=U(1)\cdot\Id_m$; that is, if and only if there exist a principal $U(1)$-subbundle $Q\to M$ of $P$ such that the natural map $Q\times_{U(1)}U(m)\xrightarrow{\sim} P$ is an isomorphism of principal $U(m)$-bundles over $M$. We denote by $\mathcal R(P)$ the space formed by all reductions of $P$ to the center. By the above equivalence of categories there exist a rank $m$ Hermitian vector bundle $E$ and a Hermitian line bundle $L$ over $M$, unique up to isomorphisms, such that $P=\mathbf{U}(E)$ and $Q=\mathbf{U}(L)$ and thus the $U(1)$-reduction condition is expressed $$\mathbf{U}(L)\times_{U(1)}U(m)\xrightarrow{\sim}\mathbf{U}(E).$$ Since there is a natural isomorphism of principal $U(m)$-bundles  $\mathbf{U}(L^{\oplus m})\xrightarrow{\sim} \mathbf{U}(L)\times_{U(1)}U(m)$, the reduction condition can be equivalently expressed as $\mathbf{U}(L^{\oplus m})\xrightarrow{\sim}\mathbf{U}(E)$ and therefore, one has:  \begin{thm}
A principal $U(m)$-bundle $P$ admits a maximally adjoint-symmetric Kaluza-Klein metric if and only if it is isomorphic to the unitary frame bundle of $L^{\oplus m}$, where $L$ is a Hermitian line bundle.
\end{thm}
Bearing in mind the equivalence of categories we get an isomorphism   $\Phi\colon L^{\oplus m}\xrightarrow{\sim} E$ of Hermitian vector bundles over $M$. Since $P=\mathbf{U}(E)\simeq\mathbf{U}(L^{\oplus m})$, the total Chern class of $P$ is $$c(P)=c(E)=(1+c_1(L))^m.$$ Hence, one has  $c_k(P)=\binom{m}{k}\cdot c_1(L)^k$ and in particular $c_1(P)=m\cdot c_1(L)$ is divisible by $m$. Thus we get: \begin{Cor} A necessary condition for a principal $U(m)$-bundle $P$ to admit a maximally adjoint-symmetric Kaluza-Klein metric, or equivalently a center reduction, is that its first Chern class $c_1(P)$ be divisible by $m$.  
\end{Cor}

For instance, if $P=\mathbf{U}(L_1\oplus\cdots\oplus L_m)$, where each $L_i$ is a Hermitian line bundle, and $\sum_{i=1}^mc_1(L_i)$ is not divisible by $m$ then $P$ does not admit a maximally adjoint-symmetric Kaluza-Klein metric. A Whitehead-type lemma argument shows that $m|c_1(P)$ is also sufficient if $\dim M\leq 3$. In particular, if $M$ is a compact surface, this is the case if and only if the sum of the Chern numbers $\sum_{i=1}^mc_1(L_i)[M]$ is divisible by $m$.

This reasoning can be extended to the case $\dim M\leq 4$ and  $m\geq 2$, proving that the first and second Chern classes define a bijection $(c_1,c_2)\colon \mathcal M_{U(m)}(M)\xrightarrow{\sim} H^2(M,\mathbb Z)\times H^4(M,\mathbb Z)$, where $\mathcal M_{U(m)}(M)$ denotes the isomorphism classes of principal $U(m)$-bundles or equivalently of rank $m$ Hermitian vector bundles. Hence, if  $\dim M\leq 4$ and $m\geq 2$, we conclude that a principal $U(m)$-bundle admits a maximally adjoint-symmetric Kaluza-Klein metric if and only if $c_1(P)=m\cdot a$, $c_2(P)=\frac{m(m-1)}{2}\cdot a^2$, with $a\in H^2(M,\mathbb Z)$.

However, the data $(L,\Phi)$ associated to the reduction to the center $Q\to M$ is not unique. One easily sees that another pair $(L',\Phi')$ corresponds to the same reduction if an only if there exists an isomorphism of Hermitian line bundles $f\colon  L'\xrightarrow{\sim} L$ such that one has a commutative diagram \[\begin{tikzcd}
	L'^{\oplus m} &&  \\
	&& E\\
	L^{\oplus m} & &
	\arrow["\Phi'","\sim"'{sloped}, from=1-1, to=2-3]
	\arrow["f^{\oplus m}"', "\wr", from=1-1, to=3-1]
	\arrow["\Phi"', "\sim"{sloped}, from=3-1, to=2-3]
\end{tikzcd}\] Denoting by $\mathcal R(E)$ the space formed by the equivalence classes $[L,\Phi]$ of pairs under this equivalence relation, one has a natural bijection $\xi\colon\mathcal R(P)\xrightarrow{\sim}\mathcal R(E)$ that maps $Q$ to the class $[L,\Phi]$ defined by any of its associated pairs. There is a well defined forgetful map $\zeta\colon \mathcal R(E)\to \mathrm{Pic}(M)$ given by $\zeta([L,\Phi])=[L]$ and we denote its image $\mathcal L(E)=\{[L]\in\mathrm{Pic}(M):L^{\oplus m}\cong E\}$. For any $[L_1],[L_2]\in\mathcal L(E)$ there is  an isomorphism of Hermitian vector bundles $$ L_1^{\oplus m}\xrightarrow{\sim} E\xrightarrow{\sim}  L_2^{\oplus m}.$$ Thus $(L_1^{-1}\otimes L_2)^{\oplus m}\simeq \underline {\mathbb C}_M$ and $L_2=L_1\otimes K$ with $K\in\Sigma_m(M)=\{ [L]\in \mathrm{Pic}(M)\colon L^{\oplus m}\simeq \underline {\mathbb C}^{\oplus m}_M\}$. It follows that if $\mathcal L(E)\neq\emptyset$, then it is a torsor under the group $\Sigma_m(M)$; that is, $\Sigma_m(M)$ acts freely and transitively on $\mathcal L(E)$.   If $L^{\oplus m}\simeq \underline {\mathbb C}^{\oplus m}_M$,  taking determinants we get  $L^{\otimes m}=\det(L^{\oplus m})\simeq \det(\underline{\mathbb C}^{\oplus m}_M)=\underline{\mathbb C}_M$. Hence there is an inclusion $\Sigma_m(M)\subset\mathrm{Pic}(M)[m]$ into the $m$-th torsion of the Picard group $\mathrm{Pic}(M)$ of  isomorphism classes of Hermitian vector bundles of $M$. The first Chern class  $c_1\colon \mathrm{Pic}(M)\xrightarrow{\sim} H^2(M,\mathbb Z)$ is a group isomorphism, thus we get $$c_1(L_2)=c_1(L_1)+c_1( K)$$
	where $c_1(K)\in H^2(M,\mathbb Z)[m]$ is an $m$-th torsion element. More importantly,  $\mathrm{Gau}(P)=\mathrm{Aut}_M(P)$ the gauge group of $P$ naturally acts on the space $\mathcal R(P)$ of its reductions to the center and we get a quotient $\boldsymbol{\mathcal R}(P)=\mathcal R(P)/\mathrm{Gau}(P)$. Similarly, the gauge group $\mathrm{Gau}(E)$ of unitary automorphisms of $E$ acts on $\mathcal R(E)$ and we get a quotient $\boldsymbol{\mathcal R}(E)=\mathcal R(E)/\mathrm{Gau}(E)$ such that the natural  bijection $\xi\colon\mathcal R(P)\xrightarrow{\sim}\mathcal R(E)$ induces an identification  $\boldsymbol{\xi}\colon\boldsymbol{\mathcal R}(P)\xrightarrow{\sim}\boldsymbol{\mathcal R}(E)$. Moreover, the forgetful map $\zeta\colon \mathcal R(E)\to \mathrm{Pic}(M)$ descends to the quotient under the action of the gauge group and gives an identification $$\boldsymbol{\zeta}\colon \boldsymbol{\mathcal R}(E)\xrightarrow{\sim}\mathcal L(E).$$Therefore, we conclude that $\mathcal L(E)$ parametrizes the reductions of $P$ to the center up to gauge equivalence and if it is non empty, then it is a $\Sigma_m(M)$-torsor and thus $$|\boldsymbol{\mathcal R}(P)|=|{\mathcal L}(E)|=|\Sigma_m(M)|\leq|H^2(M,\mathbb Z))[m]|.$$In particular, if $M$ is a manifold with finitely generated $H^2(M,\mathbb Z)$ (such as a compact manifold or a manifold with the homotopy type of a finite CW-complex) it follows that the space of reductions  of $P$ to the center, modulo gauge equivalence, is finite.
\end{Ex}

\begin{Ex}[Special unitary groups] In this case, assuming that $m\geq 2$, there exists an equivalence of categories between the category $\mathbf{Prin}({SU(m)})$ of principal $SU(m)$-bundles and the category $\mathbf{HVect}_0(m)$ of Hermitian vector bundles of rank $m$ with a fixed trivialization of its determinant line bundle, given again by the association and special unitary frame functors $$\mathbf{A}\colon \mathbf{Prin}({SU(m)})\to \mathbf{HVect}_0(m),\qquad \mathbf{SU}\colon \mathbf{HVect}_0(m)\to \mathbf{Prin}({SU(m)})$$ defined by sending a principal $SU(m)$-bundle $P$ to the unitary vector bundle $\mathbf A(P)=P\times_{SU(m)}\mathbb C^m$ associated to the standard representation of $SU(m)$ and mapping a rank $m$ Hermitian vector bundle $E$ with a fixed trivialization of its determinant  to its special unitary frame bundle $\mathbf{SU}(E)$. 

Since $SU(m)$ is a connected compact Lie group, it follows from Corollary \ref{cor:reduction-to-center} that a principal $SU(m)$-bundle $\pi\colon P\to M$ admits a maximally adjoint-symmetric Kaluza-Klein metric if and only if $P$ reduces to the center $Z(SU(m))=\boldsymbol{\mu}_m\cdot\Id_m$, where $\boldsymbol{\mu}_m$ is the discrete group formed by the $m$-th roots of unity; that is, if and only if there exist a principal $\boldsymbol{\mu}_m$-subbundle $Q\to M$ of $P$ such that the natural map $Q\times_{\boldsymbol{\mu}_m}SU(m)\xrightarrow{\sim} P$ is an isomorphism of principal $SU(m)$-bundles over $M$. We denote by $\mathcal R(P)$ the space formed by all reductions of $P$ to the center. By the above equivalence of categories there exists a rank $m$ Hermitian vector bundle $E$ over $M$, unique up to isomorphisms, such that $P=\mathbf{SU}(E)$. On the other hand the association and $\boldsymbol{\mu}_m$-adapted unitary frame functors $$\mathbf{A}\colon \mathbf{Prin}(\boldsymbol{\mu}_m)\to \boldsymbol{\mu}_m\text{-}\mathbf{HVect}(1),\qquad \mathbf{U}_{\boldsymbol{\mu}_m}\colon \boldsymbol{\mu}_m\text{-}\mathbf{HVect}(1)\to \mathbf{Prin}(\boldsymbol{\mu}_m)$$provide an equivalence of categories between principal $\boldsymbol{\mu}_m$-bundles and Hermitian line bundles endowed with a $\boldsymbol{\mu}_m$-structure for the natural inclusion $\boldsymbol{\mu}_m\hookrightarrow U(1)$. Hence there exists a  $\boldsymbol{\mu}_m$-Hermitian line bundle $L$, unique up to isomorphism, such that $Q=\mathbf{U}_{\boldsymbol{\mu}_m}(L)$  and thus the $U(1)$-reduction condition is  $$\mathbf{U}_{\boldsymbol{\mu}_m}(L)\times_{\boldsymbol{\mu}_m}SU(m)\xrightarrow{\sim}\mathbf{SU}(E).$$ Proceeding as in the unitary case, we get an isomorphism of Hermitian vector bundles  $\Phi\colon L^{\oplus m}\xrightarrow{\sim} E$ over $M$. Taking determinants we have $L^{\otimes m}\simeq\det E=\underline{\mathbb C}_M$, hence $m\cdot c_1(L)=0$.  Therefore,  one has:  \begin{thm} A principal $SU(m)$-bundle $P$ admits a maximally adjoint-symmetric Kaluza-Klein metric if and only if it is isomorphic to the unitary frame bundle of $L^{\oplus m}$, where $L$ is an $m$-th torsion  Hermitian line bundle, i.e $L^{\otimes m}\simeq\underline{\mathbb C}_M$.\end{thm} From the above isomorphism it follows that the total Chern class of $P$ is $$c(P)=c(E)=(1+c_1(L))^m.$$ Thus, $c_k(P)=\binom{m}{k}\cdot c_1(L)^k$. It follows that: \begin{Cor}\label{cor.necessary-obstructio-existence-MSKKM}
A necessary condition for a principal $SU(m)$-bundle $P$ to admit a maximally adjoint-symmetric Kaluza-Klein metric, or equivalently a  center reduction, is that its $(m-1)$-th Chern class  vanishes, $c_{m-1}(P)=0$, and each  $c_k(P)\in H^{2k}(M,\mathbb Z)[m]$ is an $m$-th torsion class for the other $k\neq 0$.  \end{Cor}

A Whitehead-type lemma argument shows that for  $\dim M\leq 4$ and  $m\geq 2$, the second Chern class defines a bijection $c_2\colon \mathcal M_{SU(m)}(M)\xrightarrow{\sim}  H^4(M,\mathbb Z)$, where $\mathcal M_{SU(m)}(M)$ denotes the isomorphism classes of principal $SU(m)$-bundles or equivalently of rank $m$ Hermitian vector bundles with trivial determinant over $M$. Hence, if  $\dim M\leq 4$ and $m\geq 2$, we conclude that a principal $SU(m)$-bundle admits a maximally adjoint-symmetric Kaluza-Klein metric if and only if $c_2(P)=\frac{m(m-1)}{2}\cdot a^2$, with $a\in H^2(M,\mathbb Z)[m]$.

	We denote by $\mathrm{Pic}_{\boldsymbol{\mu}_m}(M)$ the isomorphism classes of principal $\boldsymbol{\mu}_m$-bundles over $M$. Since $\boldsymbol{\mu}_m$ is a discrete abelian group, one has $\mathrm{Pic}_{\boldsymbol{\mu}_m}(M)=H^1(M,\boldsymbol{\mu}_m)$.  There is an exact sequence $0\to \mathbb Z\xrightarrow{m\cdot}\mathbb Z\xrightarrow{\mathbbm{e}} \boldsymbol{\mu}_m\to 1$, where $\mathbbm{e}(n)=\epsilon ^n$ and $\epsilon$ is a primitive root. The long exact cohomology sequence gives $$0\to H^1(M,\mathbb Z)\xrightarrow{m\cdot} H^1(M,\mathbb Z)\xrightarrow{\mathbbm{e}} H^1(M,\boldsymbol{\mu}_m)\xrightarrow{\delta} H^2(M,\mathbb Z)\xrightarrow{m\cdot} H^2(M,\mathbb Z).$$ Identifying $H^2(M,\mathbb Z)$ with the Picard group $\mathrm{Pic}(M)$ and denoting $\Sigma^0_m(M)=H^1(M,\mathbb Z)/mH^1(M,\mathbb Z)$ we get the short exact sequence $$0\to \Sigma^0_m(M)\to \mathrm{Pic}_{\boldsymbol{\mu}_m}(M)\xrightarrow{\mathcal{A}} \mathrm{Pic}(M)[m]\to 0$$ where $\mathcal A([Q])=[\mathbf{A}(Q)]=[ Q\times_{\boldsymbol{\mu}_m}\mathbb C]$ is the map induced by the the association functor and the forgetful functor $F\colon \boldsymbol{\mu}_m\text{-}\mathbf{HVect}(1)\to \mathbf{HVect}(1)$. As in the unitary case  we have $\mathcal L(E)$ and $\Sigma_m(M)$, which are both now included in the $m$-th torsion $\mathrm{Pic}(M)[m]$ of the Picard group. We define $\mathcal{L}(P)=\mathcal A^{-1}(\mathcal L(E))$, $\Sigma_{\boldsymbol{\mu}_m}(M)=\mathcal A^{-1}(\Sigma_m(M))$. There is a short exact sequence of groups  $$0\to \Sigma^0_m(M)\to \Sigma_{\boldsymbol{\mu}_m}(M)\to \Sigma_{m}(M)\to 0.$$ As before,  the gauge groups act on the spaces of reductions and we get the quotients $\boldsymbol{\mathcal R}(P)=\mathcal R(P)/\mathrm{Gau}(P)$, $\boldsymbol{\mathcal R}(E)=\mathcal R(E)/\mathrm{Gau}(E)$. The association functors  induce an identification $\boldsymbol{\eta}\colon \boldsymbol{\mathcal R}(P)\xrightarrow{\sim}\mathcal L(P)$ and a surjective map   $\boldsymbol{\kappa}\colon\boldsymbol{\mathcal R}(P)\to \boldsymbol{\mathcal R}(E)$ and we continue to have the identification $\boldsymbol{\zeta}\colon \boldsymbol{\mathcal R}(E)\xrightarrow{\sim}\mathcal L(E)$ induced by the forgetful map. Therefore, we conclude that $\mathcal L(P)$ parametrizes the reductions of $P$ to the center up to gauge equivalence and, if non empty, it is a $\Sigma_{\boldsymbol{\mu}_m}(M)$-torsor and thus $$|\boldsymbol{\mathcal R}(P)|=|{\mathcal L}(P)|=|\Sigma_{\boldsymbol{\mu}_m}(M)|\leq|\mathrm{Pic}_{\boldsymbol{\mu}_m}(M)|=\left |H^1(M,\mathbb Z)/mH^1(M,\mathbb Z) \right|\cdot|H^2(M,\mathbb Z)[m]|.$$In particular, if $M$ is a manifold with finitely generated $H^1(M,\mathbb Z)$ and $H^2(M,\mathbb Z)$ (such as a compact manifold or a manifold with the homotopy type of a finite CW-complex) it follows that the space of reductions  of $P$ to the center, modulo gauge equivalence, is finite.
\end{Ex}

\begin{Ex} In a previous paper  we have constructed a non-trivial one-parameter family of harmonic maps based on $\alpha$-twisted spherical harmonic immersions  with values in the complex $\pi\colon S^3\to S^2$ Hopf fibration, see \cite[Example 3]{BLATP}. This example can be generalized to any complex Hopf fibration $\pi\colon S^{2m+1}\to \mathbb C\mathbb P^{m}$. Since ${\pi_2(S^{2m+1})=0,\ m\geq1}$, applying \cite[Theorem 8]{BLATP} we can guarantee the existence of harmonic maps from any compact Riemannian manifold $(N,g)$ into any of the complex Hopf fibrations endowed with any Kaluza-Klein metric. Moreover, since $\pi\colon S^{2m+1}\to \mathbb C\mathbb P^{m}$ is a principal 
$U(1)$-bundle, it follows from Corollary \ref{cor:existence-MASKKM-if-G-has-trivial-adjoint-group} that any Kaluza-Klein metric on it is maximally adjoint-symmetric.
  \end{Ex}
 \begin{Ex} We have also constructed a non-trivial one-parameter family of harmonic maps based on $\alpha$-twisted spherical harmonic immersions  with values in the quaternionic Hopf fibration  $\pi\colon S^7\to S^4$, see \cite[Example 4]{BLATP}. This example can also be generalized to any quaternionic Hopf fibration $\pi\colon S^{4m+3}\to \mathbb H\mathbb P^{m}$. Since ${\pi_2(S^{4m+3})=0,\ m\geq1}$, applying \cite[Theorem 8]{BLATP} we can also guarantee the existence of harmonic maps from any compact Riemannian manifold $(N,g)$ into any of the quaternionic Hopf fibrations. Moreover, $\pi\colon S^{4m+3}\to \mathbb H\mathbb P^{m}$ is a principal 
$SU(2)$-bundle,  which is the unit-sphere bundle of the tautological quaternionic line bundle $\mathcal L\to\mathbb{HP}^m$. It is well known that its Chern classes are
\[
{
\begin{aligned}
c_1(\mathcal L)&=0,\qquad
c_2(\mathcal L)&=- u,\qquad
c_i(\mathcal L)&=0,\quad i\ge 3.
\end{aligned}}
\]
where $u$ is a generator of the integral cohomology ring 
$
H^*((\mathbb HP^m;\mathbb Z)
\cong \mathbb Z[u]/(u^{m+1}),\ |u|=4.
$ Therefore, thanks to Corollary \ref{cor.necessary-obstructio-existence-MSKKM} we conclude that none of the quaternionic Hopf fibrations admits a maximally adjoint-symmetric Kaluza-Klein metric.
\end{Ex}

\end{document}